\documentclass[leqno, 11pt]{article}
\usepackage{authblk}
\usepackage{graphicx} 
\usepackage{amsmath}
\usepackage{amsfonts}
\usepackage{amssymb}
\usepackage{amsthm}
\usepackage{float}
\usepackage{geometry}	
\usepackage{fontenc}
\usepackage{todonotes}
\usepackage{mathtools}
\usepackage[pdftex, backref=page]{hyperref} 
\renewcommand*{\backref}[1]{}
\renewcommand*{\backrefalt}[4]{%
	\ifcase #1 (Not cited.)%
	\or        (Cited on page~#2.)%
	\else      (Cited on pages~#2.)%
	\fi}

\newtheorem{theoremalph}{Theorem}

\newtheorem{propalph}[theoremalph]{Proposition}

\newtheorem{lemmaalph}[theoremalph]{Lemma}

\newcommand\blfootnote[1]{%
  \begingroup
  \renewcommand\thefootnote{}\footnote{#1}%
  \addtocounter{footnote}{-1}%
  \endgroup
}

\usepackage[initials]{amsrefs}
\usepackage[english]{babel}

\usepackage{hyperref}
\usepackage{amssymb}
\usepackage{graphicx}
\usepackage{mathrsfs}
\usepackage{upref,amsthm,amsxtra,exscale}
\usepackage{cite}

\usepackage{caption}
\usepackage[shortlabels]{enumitem}
\usepackage{esint}
\setlist[description]{leftmargin=\parindent,labelindent=\parindent,itemsep=1pt,parsep=0pt,topsep=0pt}

\newtheorem{theorem}{Theorem}[section]

\newtheorem{lemma}[theorem]{Lemma}
\newtheorem{proposition}[theorem]{Proposition}

\numberwithin{equation}{section}

\theoremstyle{definition}

\newtheorem{remarks}[theorem]{Remarks}
\usepackage[dvipsnames]{xcolor}

\let\div\undefined
\DeclareMathOperator{\div}{div}

\newcommand{\dist}{\mathop{\mathrm{dist}}}  
\newcommand{\link}{\mathop{\circ\kern-.35em -}}

\newcommand{\epsi}{\mbox{$\varepsilon$}}
\newcommand{\eps}{\mathchoice{\epsi}{\epsi}
	{\mbox{\scriptsize\epsi}}{\mbox{\tiny\epsi}}}

\newcommand{\ve}{\varepsilon}

\newcommand{\cH}{{\mathcal H}}

\newcommand{\Om}{\Omega}
\newcommand{\na}{\nabla}

\newcommand{\nr}{\Vert}

\newcommand{\tr}{{\rm tr}}
\newcommand{\RR}{\mathbb{R}}
\def\dist{\mathrm{dist}}

\title{Stability for overdetermined anisotropic $p$-Laplacian problems
}

\date{}
\author[1]{Andrea Cianchi\thanks{andrea.cianchi@unifi.it}}
\author[2]{João Gonçalves da Silva\thanks{joao.goncalvesdasilva@adelaide.edu.au}}
\author[2]{Giorgio Poggesi\thanks{giorgio.poggesi@adelaide.edu.au}}
\author[1]{Paolo Salani\thanks{paolo.salani@unifi.it}}

\affil[1]{Dipartimento di Matematica e Informatica ``U. Dini'', Università di Firenze, Viale Morgagni 67/A, Firenze, I-50134 Italy}

\affil[2]{School of Mathematical Sciences, Adelaide University, Adelaide SA 5005, Australia.}

\begin{document}
	
	\maketitle
	
	\begin{abstract}
This work is concerned with the stability of the Wulff shape symmetry of solutions to Serrin-type overdetermined problems for anisotropic
elliptic operators with $p$ growth in Euclidean domains. A quantitative estimate of the deviation of the domain from the symmetric configuration is offered in terms of the $L^2$-distance of the Neumann datum from a constant. A stability estimate of Lipschitz type is established in any dimension
and is shown to be optimal.
 This is the first stability result even for the classical isotropic $p$-Laplacian, with $p\neq 2$. 
	\end{abstract} 

{\NoHyper\endNoHyper}

		

	\section{Introduction}


The anisotropic $p$-Laplace operator in $\mathbb R^N$ is defined, for $N\geq 2$ and $p>1$, as
\begin{equation}\label{aug1}
\Delta_p^H u
= \div\left(H(\nabla u)^{p-1}\nabla_{\xi}H(\nabla u)\right)
\qquad\text{in }\Omega .
\end{equation}
Here:
\begin{itemize}
\item   $H:\mathbb R^N\to[0,\infty)$ is a Finsler norm;
\item $\nabla_\xi H:\mathbb R^N\to\mathbb R^N$ denotes the  gradient of $H$;
\item $u:\Omega\to\mathbb R$;
\item $\Omega$ is a domain in $\mathbb R^N$, namely a bounded connected
open set.
\end{itemize}
Loosely speaking, a Finsler norm is a nonnegative function on $\mathbb R^N$ which enjoys all properties of a standard norm, save that the homogeneity assumption is weakened by just requiring positive homogeneity. Hence, it need not be an even function. A precise definition of Finsler norm is recalled in the next section.
\\ When
$H(\xi)=|\xi|$, the Euclidean norm, the definition \eqref{aug1} reproduces the classical $p$-Laplacian.  

The operator $\Delta_p^H$ arises in connection with the Euler equation
of Dirichlet type integrals depending on $H(\nabla u)$ of the form $$\frac1p
\int_\Omega
H(\nabla u)^p\,dx.$$ 
Standard arguments from the Calculus of Variations ensure that the 
Dirichlet problem 
\begin{equation}\label{eq:general torsion problem}
\begin{cases}
\Delta_p^H u= N & \text{in }\Omega,\\
u=0 & \text{on }\partial\Omega,
\end{cases}
\end{equation}
%
admits a unique weak solution in the Sobolev space $W^{1,p}_0(\Omega)$.

The focus of the present paper is on an overdetermined  problem
which includes an additional Neumann boundary
condition to the zero Dirichlet datum in \eqref{eq:general torsion problem}. A special case of a celebrated result by
J.~Serrin~\cite{Serrin}, dealing with  the standard
Laplacian, tells us that, if there exists a solution to the problem:
\begin{equation}\label{aug4}
\begin{cases}
\Delta u=N & \text{in }\Omega\\
u=0 & \text{on }\partial\Omega\\
|\nabla u|=c & \text{on }\partial\Omega
\end{cases}
\end{equation}
for some constant  $c$, in a domain
$\Omega$ with $\partial\Omega\in C^2$, then $\Omega$ is necessarily a
ball and hence $u$ is radially symmetric. Serrin's result has been the subject of a variety of extensions and variants in diverse directions over the last half-century, including anisotropic versions involving the operator $\Delta_p^H$.

A natural counterpart of \eqref{aug4} for the latter operator  reads:
\begin{equation}\label{aug5}
\begin{cases}
\Delta_p^H u=N & \text{in }\Omega,\\
u=0 & \text{on }\partial\Omega,\\
H(\nabla u)=c & \text{on }\partial\Omega.
\end{cases}
\end{equation}
The problem \eqref{aug5} has been addressed in
\cite{CS} and \cite{WX} for $p=2$ and in
\cite{BC} for arbitrary $p>1$.
Results from these papers assert that an analogue of Serrin's theorem
holds for \eqref{aug5}, under the assumption that 
\begin{align*}
    H^2\in C^2_+(\mathbb R^N\setminus\{0\}).
\end{align*}
This notation means that $H^2\in C^2(\mathbb R^N\setminus\{0\})$  and its  Hessian matrix $\nabla_\xi^2 H^2$ is positive definite at every point  $\RR^N\setminus\{0\}$, with eigenvalues uniformly bounded away from zero. Hence, 
\begin{equation}\label{eq:ellipticity assumption on V}
\lambda |\xi|^2
\le
\nabla_\xi^2 H^2(\eta)\,\xi\cdot\xi
\le
\Lambda |\xi|^2 \qquad\text{for}\,\, \eta\in \mathbb{S}^{N-1}\,\, \text{and}\,\, \xi\in\RR^N,
\end{equation}
for some constants $\Lambda \geq \lambda >0$. 

The formulation of the conclusions about problem \eqref{aug5}
calls into play the dual Finsler norm
$H_{0}:\mathbb R^N\to[0,\infty)$
to $H$, given by
\begin{equation}\label{eq:dual norm}
H_{0}(x)=
\sup_{\xi\neq0}
\frac{x\cdot\xi}{H(\xi)}
\qquad \text{for $x\in\mathbb R^N$.}
\end{equation}
The corresponding balls
$B_r^{H_{0}}(x_0)$,
centered at $x_0\in\mathbb R^N$ and with radius $r$,  are defined as
\begin{equation}\label{aug9}
B_r^{H_{0}}(x_0) =\bigl\{x\in\mathbb R^N:\,H_{0}(x-x_0)<r \bigr\},
\end{equation}
and are usually called Wulff balls or Wulff shapes in the literature.

The symmetry result for 
the problem \eqref{aug5} reads as follows.
In its statement,  $p'=\frac{p}{p-1}$, the H\"older conjugate of $p$.
\medskip

\begin{theoremalph}[\cite{CS}, \cite{BC}]\label{cor:Anisotropic Overdetermined Problem}
Let $\Omega$ be a domain in $\mathbb R^N$ with 
$\partial\Omega\in C^2$. Let $H$ be a Finsler norm such that $H^2\in C^2_+(\mathbb R^N\setminus\{0\})$.
Assume that there exists a weak solution $u$ to the problem
\eqref{aug5} for some constant $c$. Then there exist
$x_0\in\mathbb R^N$ and $r>0$ such that
\begin{equation}\label{aug10}
\Omega=B_r^{H_{0}}(x_0),
\end{equation}
and
\begin{equation}\label{eq:model solution}
u(x)
=
\frac{
H_{0}(x-x_0)^{p'}
-r^{p'}}
{p'}
\qquad
\text{for $x\in B_r^{H_{0}}(x_0)$.}
\end{equation}
\end{theoremalph}

Since
\[
H_{0}(x)=|x| \qquad\text{when } H(\xi)=|\xi|,
\]
Theorem~A recovers Serrin's theorem on the problem \eqref{aug4}, as well as its extension to the standard $p$-Laplace equation from \cite{GarofaloLewis}. Alternate approaches and generalizations for isotropic operators can be found in 
 \cite{FarinaKawohl} and \cite{FraGaKa}. A symmetry result for overdetermined problems for Monge-Amp\`ere equations associated with Finsler norms is the subject of \cite{CiSa_JFA}.

Here, we are concerned with the question of the stability of the
conclusion \eqref{aug10} under perturbations of the condition
$H(\nabla u)=c$
on $\partial\Omega$. Assume that $u$ is the weak solution to the Dirichlet problem
\eqref{eq:general torsion problem}
on a sufficiently regular domain $\Omega$.
Our main result provides an estimate for the distance of
$\Omega$ from a suitable Wulff ball
$B_r^{H^o}(x_0)$
in terms of the deviation of $H(\nabla u)$ from a constant
on $\partial\Omega$. 

The distance of $\Omega$ from a Wulff ball of suitable radius $R$ and center $x_0$ can be measured through the $L^2(\partial \Omega)$ distance of $H_0(x-x_0)$ from $R$. The radius $R$ is defined by
\begin{align}
    \label{R}
    R=  \left(\frac{1}{\mathcal{H}^{N-1}(\partial \Omega)}\int_{\partial \Omega} H(\nabla u)\,d\mathcal{H}^{N-1}(x) \right)^{p-1},
\end{align}
namely  the $(p-1)$-th power of the average of $H(\nabla u)$ over $\partial \Omega$ with respect to the $(N-1)$-dimensional Hausdorff measure $\mathcal H^{N-1}$.
\\ In fact, we establish an even stronger bound, given by  the  $L^2(\partial \Omega)$ distance of the anisotropic Gauss map $R\nu_H$ from $(x-x_0)$. Here, $\nu_H$ stands for the anisotropic normal to $\partial \Omega$, defined as 
 \begin{equation}\label{eq: def_anisotropic normal}
    \nu_H = \na_{\xi} H \left( \nu \right),
    \end{equation}
where $\nu$ denotes the outward  standard normal unit vector to $\partial \Omega$.


 \begin{theorem}\label{thm:closeness to one ball}
        Let $\Omega$ be a domain in $\mathbb R^N$ with $\partial \Omega \in C^{2}$. Assume that $H$ is a Finsler norm such that $H\in C^{2,\gamma}_{\text{loc}}\left(\RR^N\setminus \{0\}\right)$ for some  $\gamma\in(0,1)$  and $H^{2}\in C^{2}_{+}(\RR^N\setminus\{0\})$. 
        Let $u$ be the weak solution to \eqref{eq:general torsion problem}.
        Then, there exists $x_0\in \RR^N$ such that  
        \begin{equation}\label{eq: W12 stability result}
        \begin{split}
        &\nr R - H_{0}(x-x_0) \nr_{L^2(\partial \Omega)} + \left\|R\nu_{H}-(x-x_0)\right\|_{L^{2}(\partial \Omega)}\leq C \,\|R^{1/(p-1)}-H(\nabla u)\|_{L^{2}(\partial \Omega)},
        \end{split}
        \end{equation}
        where $C$ is a positive constant depending on $N$, $p$, the constants
       $\lambda$ and $\Lambda$ in \eqref{eq:ellipticity assumption on V}, $\gamma$, $\|H\|_{C^{2,\gamma}(\mathbb{S}^{N-1})}$, the diameter of $\Omega$, and 
        the $C^{2}$ regularity of~$\partial \Omega$.
        \\ {\color{black} Moreover, the result is {\color{black} optimal}, in the sense that the inequality \eqref{eq: W12 stability result} fails if the right-hand side is replaced with a function of $\|R^{1/(p-1)}-H(\nabla u)\|_{L^{2}(\partial \Omega)}$ decaying faster then linearly at zero.}
    \end{theorem}

{\color{black} In the special case when $H(\xi) = | \xi |$ and $p=2$, namely when the differential operator is the plain Laplacian, Theorem \ref{thm:closeness to one ball} reproduces the
Lipschitz stability result for the classical Serrin problem~\eqref{aug4} established in \cite[Theorem 4.4]{MP_MinE}.} On the other hand,  the result of Theorem \ref{thm:closeness to one ball} is new even for the classical $p$-Laplacian, with $p\neq 2$. Actually, most of the available stability results for Serrin-type overdetermined problems involve the classical Laplacian. They use diverse measures of the deviation of the Neumann datum from a constant and various measures of the closeness of $\Omega$ to the symmetric configuration -- see, e.g., \cite{ABR_ADE, BNST_JDE, CMV_AMPA, Fe_SJMA, GO_CVPDE, MP_IUMJ, MP_CVPDE_Nearly, MP_MinE}.
  Extensions to mixed boundary value conditions are considered in \cite{MP, Po_TAMS, PPR_MZ}, whereas the case of non-constant data is covered in \cite{On_MinE}. The stability with respect to the Dirichlet datum -- called stability for the reverse Serrin problem -- is the subject of \cite{MMP_JGA} (see also \cite{LiXieYang2026}).
Multi-phase operators are considered in \cite{CPY_NA}, whereas Monge-Amp\`ere  and more general Hessian operators are treated in \cite{BNST_AMPA} and \cite{GMPP_2025}. 
Fourth order operators are dealt with in \cite{OkOn_JDE}.
Nonlocal operators have been recently addressed in \cite{CDPPV_TAMS, DPTV_JMPA, DPTV_TAMS, DPTV_AM}.

    \begin{remarks}
    \begin{enumerate}[(i)]
    \item The second norm on the left-hand side of the inequality \eqref{eq: W12 stability result} dominates the first one, since
   \begin{align}
       \label{aug20}
       \nr R - H_{0}(x-x_0) \nr_{L^2(\partial \Omega)}  \le \sqrt{\frac{2}{\lambda}}\nr R \, \nu_H - (x-x_0) \nr_{L^2(\partial\Omega)} ,
   \end{align}
where $\lambda$ is the constant appearing in \eqref{eq:ellipticity assumption on V} -- see \eqref{eq:easy inequality} in the proof of Theorem~\ref{thm:closeness to one ball}. For convenience, the inequality \eqref{eq: W12 stability result} is stated with both quantities on the left-hand side, since the former provides a direct explicit information on the closeness of $\Omega$ to $B_R^{H_0}(x_0)$.
\item As will be shown in Proposition \ref{prop:sep}, the inequality \eqref{eq: W12 stability result} continues to hold with the choice
     \begin{equation}\label{Rbis}
            R= \frac{N| \Omega|}{P_H(\Omega)},
 %
        \end{equation} 
         where $|\Omega|$ stands for the Lebesgue measure of $\Omega$ and $P_H(\Omega)$ denotes its   anisotropic perimeter,   defined by
    \begin{equation}\label{eq: def_anisotropic perimeter}
    P_H(\Omega) = \int_{\partial \Omega} H(\nu)\,d\mathcal{H}^{N-1}(x).
    \end{equation}
 In fact, if $u$ is a solution to the overdetermined problem \eqref{aug5}, then this choice of $R$ matches \eqref{R}. This is a consequence of equation \eqref{sep11} in the proof of  Proposition \ref{prop:sep}.

\item The result of Theorem \ref{thm:closeness to one ball} is \lq\lq global’’, in the sense that no a priori smallness assumption on the deviation of the Neumann datum from a constant is required. By contrast, such an assumption affects the 
only available  result in the literature on the stability of the conclusions of Theorem A, which can be found in 
 \cite{SZ_JFA}. The result from \cite{SZ_JFA} is limited to the case when $p=2$. Moreover, the stability established in \cite{SZ_JFA} is  of H\"older type, and hence weaker than the {\color{black} Lipschitz} stability provided by the inequality \eqref{eq: W12 stability result}.

\item The dependence of the constant in \eqref{eq: W12 stability result} on the regularity of the domain cannot be dispensed with.  It prevents so-called bubbling phenomena, like those discussed  e.g. in \cite{BNST_JDE, CM_CPAM, DMMN, Po_JMPA}. 
\end{enumerate}
\end{remarks}

A critical ingredient
in our approach to Theorem \ref{thm:closeness to one ball} is an integral identity, of possible independent interest, for the weak solution $u$ to the Dirichlet problem \eqref{eq:general torsion problem}. 
Such an identity is the content of  Theorem \ref{thm:Integral Identity Anisotropic Problem} in   Section \ref{section:fundamental identity and rigidity}, and provides us with a nonlinear and anisotropic version of a result from \cite[Theorem 2.1]{MP_IUMJ}. 
In Section \ref{section:fundamental identity and rigidity},  a direct derivation of Theorem \ref{cor:Anisotropic Overdetermined Problem} from Theorem \ref{thm:Integral Identity Anisotropic Problem} is also offered.
The proof of the latter theorem relies, in turn, upon various properties of the Finsler norms $H$ introduced above as well as results from linear algebra, which are collected in 
Section \ref{section:background results}. 
Certain qualitative properties of the solution to the Dirichlet problem \eqref{eq:general torsion problem} are also 
required in the proof of
Theorem \ref{thm:Integral Identity Anisotropic Problem}. They are established in Section 
 \ref{subsec: on weak solutons to torsion problems}, together with ad hoc precise quantitative bounds for the relevant solution and its gradient. These bounds play a role in Theorem \ref{thm:Main stability result}, 
 which provides us with a fundamental estimate for the solution to the Dirichlet problem \eqref{eq:general torsion problem} via an integral quantity appearing in   Theorem \ref{thm:Integral Identity Anisotropic Problem}. Theorem \ref{thm:Main stability result} is stated and established in the final Section \ref{sec:proof of main stability results}, where the proof of Theorem \ref{thm:closeness to one ball} is also accomplished.

	\section{Preliminaries on matrices   and norms}\label{section:background results}
    \subsection{Matrices}
	Given a  matrix $A = \left(a_{ij}\right) \in \mathbb{R}^{N\times N}$,
    we denote by $\tr(A)$ its trace, and by $|A|$ its Frobenius norm, given by
    $$
    |A| = \sqrt{\sum_{i,j=1}^{N} \left(a_{ij}\right)^2}
    $$ 
  One has that
    \begin{equation}\label{ineq:trace-frobenius}
    \tr(A^2)\leq |A|^2,
    \end{equation}
and  equality holds if and only if $A$ is symmetric.
\\
    The following lemma is a generalization of Newton's inequality, which can be found in \cite{CS}. 
    In the statement, $I$ denotes the identity matrix in $\mathbb R^N$.
	\begin{lemma}[Lemma 3.2, \cite{CS}]\label{lem:lemma 3.2 in CS}
		Let $B$ and $D$ be symmetric matrices in $\mathbb{R}^{N\times N}$, and let $B$ be positive semidefinite. Set $A= BD$. Then, 
		\begin{equation}\label{eq:Newton ineq}
			\tr(A^2) -\frac{\tr(A)^2}{N}\geq 0.
		\end{equation}
		Moreover, if $\text{tr}(A) \neq 0$ and equality  holds in \eqref{eq:Newton ineq}, then 
		\begin{equation}\label{eq:equality case in Newton}
			A = \frac{\tr(A)}{N} I,
		\end{equation}
		 and $B$ is positive definite.
	\end{lemma}
    
   In fact, as shown in the proof of \cite[Proposition $3.7$]{DMMN}, if the matrix $B$  is positive definite,  a quantitative version of the inequality \eqref{eq:Newton ineq} holds. Here, we provide an alternative argument that leads to a slightly more general statement, which is the content of the following lemma.

    \begin{lemma}\label{lem:quantitative version of lemma 3.2 in CS}
        Let $B$ and $D$ be symmetric matrices in $\mathbb{R}^{N\times N}$. Assume that
        \begin{equation}\label{eq:eigenvalue control}
        \sigma_{1}|\xi|^2 \leq B \xi\cdot \xi \leq \sigma_{2}|\xi|^2\quad \text{for}\,\, \xi\in\RR^N,
        \end{equation}
        and for some constants $\sigma_{2}\geq \sigma_1>0$. Set $A = BD$.\\
       Then,
\begin{equation}\label{eq:quantitative Newton inquality}
           \tr(A^2)-\frac{\tr(A)^2}{N}\leq \left|A - \frac{\tr(A)}{N}I \right|^2\leq N^2\,\frac{\sigma_2}{\sigma_1}\left(\tr(A^2)-\frac{\tr(A)^2}{N}\right) \,,
        \end{equation}
 and the equality holds in the first inequality if and only if $A$ is symmetric.
    \end{lemma}
    \begin{proof}
    Assume that $M\in \mathbb R^{N\times N}$.
 By Young's inequality, the following chain holds:
    \begin{equation}\label{NA_1}
        \begin{split}
            \tr(M^2)-\frac{\tr(M)^2}{N}&=\sum_{i,j=1}^{N} m_{ij}m_{ji} -\frac{\tr(M)^2}{N}\leq \sum_{i,j=1}^{N} \left(\frac{m_{ij}^2}{2} +\frac{m_{ji}^2}{2}\right) -\frac{\tr(M)^2}{N}\\
            &= \sum_{i,j=1}^{N} \left(m_{ij}-\frac{\tr(M)}{N}\delta_{ij}\right)^2 =  \left|M - \frac{\tr(M)}{N}I_{N}\right|^2.
        \end{split}
    \end{equation}
    Here, $\delta_{ij}$ denotes the Kronecker delta.
    Notice that equality holds in \eqref{NA_1} if and only if $M$ is symmetric.
    This proves the first inequality in \eqref{eq:quantitative Newton inquality} and the  pertaining equality conditions.
    \\ 
As for the second inequality,  observe that, since $B$ is symmetric and positive definite, there exists a unique symmetric and positive definite matrix $B^{1/2}$ such that $B = \left(B^{1/2}\right)^{2}$. Moreover, the inverse of $B^{1/2}$, denoted by $B^{-1/2}$, is also positive definite and symmetric. Now set
$$
S=B^{1/2}D B^{1/2}\,.
$$
Then,  
    $$
    S=B^{1/2}D B^{1/2} = B^{-1/2}AB^{1/2}\,, \quad S^2=B^{1/2}DBDB^{1/2} = B^{-1/2}A^2B^{1/2}\,.
    $$
    Therefore, $S$ is similar to $A$ and  $S^2$ is similar to $A^2$.
    As the trace operator is invariant under similarity, 
    \begin{equation}\label{eq:equal traces}
    \tr(A) = \tr(S)\quad \text{and}\quad \tr(A^2) =\tr(S^2).
    \end{equation}
    Hence,  
    \begin{equation}\label{new:paolo}
    \left|A-\frac{\tr(A)}{N}I\right|=\left|B^{1/2}SB^{-1/2}-\frac{\tr(S)}{N}I\right|=\left|B^{1/2}\left(S-\frac{\tr(S)}{N}I\right)B^{-1/2}\right|\,.
    \end{equation}
   Owing to \eqref{eq:eigenvalue control}, we have that
   $$
    \left|B^{1/2}\right|\leq \sqrt{N\sigma_2},\quad \text{and}\quad \left|B^{-1/2}\right|\leq \sqrt{\frac{N}{\sigma_1}}.
    $$
Combining these inequalities with equation \eqref{new:paolo}, and using the fact that the Frobenius norm is sub-multiplicative, one can deduce that
   \begin{equation}\label{new:paolo2}
   \left|A-\frac{\tr(A)}{N}I\right|^2\leq N^2\,\frac{\sigma_2}{\sigma_1}\,\left|S-\frac{\tr(S)}{N}I\right|^2\,,
   \end{equation}
   On the other hand, since $S$ is symmetric,
   $$
   \left|S-\frac{\tr(S)}{N}I\right|^2=\tr(S^2)-\frac{\tr(S)^2}{N}\,.
   $$
   Coupling the latter identity with \eqref{new:paolo2}, and using \eqref{eq:equal traces} imply the second  inequality in \eqref{eq:quantitative Newton inquality}.
    \end{proof}
	\subsection{Finsler Norms}
	A Finsler norm in $\mathbb{R}^N$ is a function 
 $H:\mathbb{R}^N\rightarrow [0,\infty)$ satisfying the following properties:
	\begin{align}
		& H \text{ is convex}; \label{eq:property 1 of norms}\\
		& H(\xi)\geq 0\,\,\text{for}\,\, \xi\in \mathbb{R}^N,\,\, \text{and}\,\, H(\xi) = 0 \text{  if and only if  } \xi =0; \label{eq:property 2 of norms}\\
		& H(t\xi) = tH(\xi) \,\,\text{for}\,\, \xi \in \mathbb{R}^N \,\, \text{and}\,\, t>0. \label{eq:property 3 of norms} 
	\end{align}
   Notice that the triangle inequality holds under the assumptions \eqref{eq:property 1 of norms} -- \eqref{eq:property 3 of norms}. The standard reverse triangle inequality has to be replaced with
\begin{align}
    \label{rev-triang}
    |H(\xi) - H(\eta)|\leq \max \{H(\xi - \eta), H(\eta - \xi)\} \quad \text{for $\xi, \eta \in \RR^N$.}
\end{align}
	The dual Finsler norm $H_0$ of $H$ is defined as in \eqref{eq:dual norm}.  Thus, $H$ is the support function of the convex set $B_{1}^{H_0}(0)$.
	Since 
	\begin{equation*}
		H(\xi) = \max_{x\neq 0} \frac{x\cdot \xi}{H_0(x)} \quad \text{for} \,\, \xi\in \RR^{N},
	\end{equation*}
	we also have that  $H_0$ is the support function of the convex set $B_{1}^{H}(0)$.
    \\ Differentiability properties of $H$ are related to geometric properties of $B_{1}^{H_0}(0)$,  and analogously for $H_0$ and $B_{1}^{H}(0)$. In particular,
	\begin{equation}\label{eq:differentiability of dual norm}
		H_0 \in C^{1}(\RR^N\setminus \{0\})\quad \text{if and only if}\quad B_{1}^{H}(0) \text{ is strictly convex}.
	\end{equation}
	A parallel property holds, of course, by exchanging the roles of $H$ and $H_0$. We refer the reader to \cite[Section 1.7]{Schneider} for additional details.
 Further properties of $H$ and $H_0$ are summarized in the following lemma.
	\begin{lemma}{\em(\cite[Lemma $3.1$]{CS})}\label{lem:inversion lemma}
		Let $H\in C^{1}\left(\RR^N\setminus \{0\}\right)$ be a Finsler norm in $\RR^N$ with $B_{1}^H(0)$ strictly convex. Let $H_0$ be the dual Finsler norm as defined in \eqref{eq:dual norm}. Then 
		\begin{align}
				&H(\nabla H_0(x)) = 1 \text{ for all } x\in \RR^N\setminus\{0\},\label{eq:property 1 grad of norms}\\
				& H_0(\nabla_{\xi} H(\xi)) = 1 \text{ for all } \xi\in \RR^N\setminus\{0\}.\label{eq:property 2 grad of norms}
		\end{align}
		Furthermore, the map $H\nabla_{\xi} H:\RR^N\rightarrow \RR^N$ is invertible and 
		\begin{equation}\label{eq:inverse maps 2}
			\left(H\nabla_{\xi} H\right)^{-1} = H_0\nabla H_0. 
		\end{equation}
		Here, $H\nabla_{\xi} H$ and $H_0\nabla H_0$ are extended by continuity as zero at zero.
	\end{lemma}

	Now assume that $H^2\in C^{2}_{+}\left(\RR^N\setminus\{0\}\right)$. Then $B_{1}^{H}(0)$ is uniformly convex in the sense that the principal curvatures of its boundary are bounded away from zero.
 These assumptions on $H$ are inherited by $H_{0}$. Indeed,
  equation \eqref{eq:inverse maps 2} tells us that  $\nabla \big(\frac 12 H_0^2\big)$ and $\nabla_\xi (\frac 12 H^2)$ are inverses of each other.  Thus,  their Jacobian matrices are inverses of each other at corresponding points; namely:
$$
\nabla^2 \big(\tfrac 12 H_0^2\big)(x)=\left(\nabla_\xi^2 \big(\tfrac 12 H^2\big)\big(\nabla \big(\tfrac 12 H_0^2\big)(x)\big)\right)^{-1} \quad\text{for} \,\, x\in\RR^N\,.
$$
Consequently, the eigenvalues of $\nabla \big(\frac 12 H_0^2\big)$ are the reciprocal of those of $\nabla_\xi (\frac 12 H^2)$, and \eqref{eq:ellipticity assumption on V} implies that
\begin{align}
    \label{NA_4}\frac 4{\Lambda}|x|^2\leq\nabla^2H_0^2(\eta)x\cdot x\leq\frac 4{\lambda}|x|^2\quad\text{for}\,\, \eta\in \mathbb{S}^{N-1}\,\, \text{and }\,\, x\in\RR^N\,.
\end{align}
    The property \eqref{eq:property 3 of norms} ensures that
	\begin{equation}\label{eq:derivative of norm}
		\nabla_{\xi}H(t\xi) = \nabla_{\xi}H(\xi) \quad \text{for } \xi \in \RR^N\setminus \{0\} \text{ and } t >0,
	\end{equation} 
	and, by Euler's homogeneous function theorem, 
	\begin{equation}\label{eq:inner product grad of norm with point}
		 \nabla_{\xi}H(\xi)\cdot \xi = H(\xi), \quad \nabla_\xi^2 H(\xi)\,\xi=0, \quad \nabla^{2}_{\xi}H^2(\xi)\xi = \nabla_{\xi}H^2(\xi), \quad \text{and}\quad \nabla_{\xi}^2H^2(\xi)\xi\cdot \xi = 2H^{2}(\xi) 
	\end{equation}
   for $\xi \in \RR^N$,
    where the left-hand side of the identities above is taken to be zero at $\xi = 0$. Analogous identities hold for $H_0$.\\
    Thanks to these properties of $H$ and $H_0$, the assumption  \eqref{eq:ellipticity assumption on V} and its counterpart for $H_0$
    imply that 
    \begin{equation}\label{eq:norm equivalency}
		 \sqrt{\frac{\lambda}{2}}|\xi|\leq H(\xi)\leq  \sqrt{\frac{\Lambda}{2}} |\xi|\quad \text{and}\quad  \sqrt{\frac{2}{\Lambda}}|x|\leq H_{0}(x)\leq \sqrt{\frac{2}{\lambda}}|x|
	\end{equation}
    for  $\xi\in\RR^N$ and $x\in\RR^N$.

    Notice that, combining \eqref{eq:property 1 grad of norms} and \eqref{eq:property 2 grad of norms}, the homogeneity of $H$ and $H_0$ and \eqref{eq:norm equivalency} yield:
    \begin{equation}\label{lemmagradients}
    \sqrt{\frac\lambda2}\leq|\nabla_{\xi} H|\leq\sqrt{\frac\Lambda2}\,,\qquad
    \sqrt{\frac2\Lambda}\leq|\nabla H_0|\,\leq\sqrt{\frac2\lambda}\quad\text{in }\RR^N\setminus\{0\}\,.
    \end{equation}
    Now, for $p>1$,  set 
 \begin{align}
     \label{V}
      V(\xi)= \frac{1}{p}H(\xi)^p \quad \text{for $\xi \in \mathbb R^N$}
 \end{align}
and
 \begin{align}
     \label{V0}
     V_0(x)= \frac{1}{p'}H_0(x)^{p'}\quad \text{for  $x \in \mathbb R^N$.}
 \end{align}
 
\begin{lemma}\label{lem:ellipticity}
Assume that $H\in C^1(\mathbb R^N\setminus\{0\})$ is a Finsler norm such that $B_{1}^{H}(0)$ is strictly convex. Then the map $\nabla_\xi V:\RR^N\rightarrow \RR^N$ is invertible and 
\begin{equation}\label{eq:inverse maps p}
\left(\nabla_{\xi} V\right)^{-1}=\nabla V_0\,.
\end{equation}
Here, $\nabla_\xi V$ and $\nabla  V_0$
are defined by continuity as zero at zero.
\\
Furthermore, if $H^2\in C^2_+(\mathbb R^N\setminus\{0\})$, then 
\begin{equation}\label{bound-V}
\frac{1}{p}\left(\frac{\lambda}{2}\right)^{p/2}|\xi|^p\leq V(\xi)\leq \frac{1}{p}\left(\frac{\Lambda}{2}\right)^{p/2}|\xi|^p\,,\quad
\frac{1}{p'}\left(\frac{2}{\Lambda}\right)^{p'/2}|x|^{p'}\leq V_0(x)\leq \frac{1}{p'}\left(\frac{2}{\lambda}\right)^{p'/2}|x|^{p'}\,,
\end{equation}
and
\begin{equation}\label{ellip-Vp}
         \lambda_p H(\eta)^{p-2}|\xi|^2\leq  \nabla^{2}_{\xi}V(\eta)\xi \cdot \xi\leq \Lambda_p H(\eta)^{p-2}|\xi|^2\,\, \text{for}\,\, \eta\in \mathbb{S}^{N-1}\,\, \text{and }\,\, \xi\in\RR^N,
    \end{equation}
    \begin{equation}\label{ellip-Vp0}
         \lambda_p^0 H_0(\eta)^{p'-2}|x|^2\leq \nabla^{2}_{\xi}V_0(\eta)x \cdot x\leq \Lambda_p^0 H_0(\eta)^{p'-2}|x|^2\,\, \text{for}\,\, \eta\in \mathbb{S}^{N-1}\,\, \text{and }\,\, x\in\RR^N,
    \end{equation}
    where
    \begin{equation}\label{lambdap}\begin{array}{ll}
    \lambda_p=\dfrac{\min\{1,p-1\}\lambda}2,\,\,\,\Lambda_p=\dfrac{\max\{1,p-1\}\Lambda}2,\\
    \\
    \lambda_p^0=\dfrac{2\min\{1,p'-1\}}{\Lambda},\,\,\,\Lambda_p^0=\dfrac{2\max\{1,p'-1\}}{\lambda}\,,
    \end{array}
    \end{equation}
    with $\lambda$ and $\Lambda$ being the constants appearing in \eqref{eq:ellipticity assumption on V}.
\end{lemma}
\begin{proof}
A straightforward computation based on \eqref{eq:inverse maps 2} and the homogeneity of $V$ gives \eqref{eq:inverse maps p}, while \eqref{bound-V} is directly inferred from \eqref{eq:norm equivalency}.
\\
To prove \eqref{ellip-Vp}, notice that
\begin{equation}\label{1}
\begin{array}{rl}H(\eta)^{2-p}\nabla_\xi^2V(\eta)
&=
(p-1)\,
\nabla_\xi H(\eta)\otimes\nabla_\xi H(\eta)
+
H(\eta)\,
\nabla_\xi^2H(\eta)=\\
\\
&=\dfrac12\nabla_\xi^2H^2(\eta)\,+(p-2)\nabla_\xi H(\eta)\otimes\nabla_\xi H(\eta)\,.
\end{array}
\end{equation}
Since $\nabla_\xi H(\eta)\otimes\nabla_\xi H(\eta)$ is a positive semi-definite matrix with $(n-1)$ vanishing eigenvalues and one  eigenvalue equal to $|\nabla_\xi H(\eta)|^2$, equation
\eqref{ellip-Vp} can be deduced 
via \eqref{eq:ellipticity assumption on V} and \eqref{lemmagradients}.
\\ 
Next,  
equation \eqref{NA_4} is the counterpart of \eqref{eq:ellipticity assumption on V} for $H_0$. Replacing \eqref{eq:ellipticity assumption on V} with \eqref{NA_4} in the proof of \eqref{ellip-Vp} yields \eqref{ellip-Vp0}.
\end{proof}

	\section{On weak solutions to the $p-$torsion problem \eqref{eq:general torsion problem}}\label{subsec: on weak solutons to torsion problems}
 This section is devoted to properties of the weak solution to the Dirichlet problem
\eqref{eq:general torsion problem}
    in  a bounded open set $\Omega \subset \mathbb{R}^N$.
 Recall that
a function $u\in W^{1,p}_{0}(\Omega)$ is  a weak solution to \eqref{eq:general torsion problem}
    if
\begin{equation}\label{eq:def of weak sol}
		\int_{\Omega} \nabla_{\xi}V(\nabla u)\cdot \nabla \varphi\,dx = -N\int_{\Omega} \varphi\,dx
	\end{equation}
     for every $\varphi\in W^{1,p}_{0}(\Omega)$. 

We begin by recalling the regularity properties of the solution to \eqref{eq:general torsion problem} which play a role in our proofs .
     
\begin{propalph}
    \label{regularity}
Assume that $\Omega$ is a domain in $\mathbb R^N$ with 
$\partial\Omega\in C^2$ and $H$ is a Finsler norm such that $H^2\in C^2_+(\mathbb R^N\setminus\{0\})$.
Let $u$ be a weak solution to the Dirichlet problem \eqref{eq:general torsion problem} and let $V$ be the function associated with $H$ as in \eqref{V}.
\\ (i) There exists $\alpha \in (0,1)$ and $K>0$ such that $u\in C^{1,\alpha}(\overline{\Omega})$  
and 
        \begin{equation}\label{eq: C 1 alpha regularity}
            \|u\|_{C^{1,\alpha}(\overline{\Omega})} \leq K.
        \end{equation}
        The exponent $\alpha$ depends on $N$, $p$ and the constants $\lambda$, and $\Lambda$ appearing in \eqref{eq:ellipticity assumption on V}.The constant $K$ depends  on $N$, $p$, the constants $\lambda$ and $\Lambda$ in \eqref{eq:ellipticity assumption on V},  the diameter of $\Omega$ and the $C^{2}$ regularity of $\partial \Omega$.
       \\ (ii) One has that
       $ \nabla_{\xi}V(\nabla u)\in W^{1,2}(\Omega)$ and there exists a constant $K>0$ such that
\begin{align}
    \label{regularity2}
   \|\nabla_{\xi}V(\nabla u)\|_{W^{1,2}(\Omega)} \leq K.
\end{align}
The constant $K$ depends on $N$,  p, the constants $\lambda$ and $\Lambda$ appearing in \eqref{eq:ellipticity assumption on V},  $|\Om|$, and the $C^{2}$ regularity of $\partial\Om$.
\end{propalph}

Part (i) of the statement of Proposition \ref{regularity}
is classical. It follows from global $L^{\infty}$ bounds -- see e.g. \cite{Talenti} -- coupled with 
H\"older regularity results from \cite{L}. We refer to the recent contribution \cite{Antonini} for a comprehensive proof and a precise description of the dependence of the constants $\beta$ and $K$. 
\\  Part (ii) follows from   \cite[Theorem $2.4$]{ACCFM} in the case when $H$  a classical norm, namely when \eqref{eq:property 3 of norms} is replaced with the stronger assumption $H(t\xi) = |t|H(\xi)$ for $t\in \mathbb R$. The result continues to hold, with minor changes in the proof, under the current hypothesis \eqref{eq:property 3 of norms} as shown in \cite{ACCFM-new}.

 \smallskip
The following two propositions deal with basic comparison results for functions subject to differential conditions dictated by the Finsler $p$-Laplace operator in a domain $\Omega$ and pointwise conditions on $\partial \Omega$.
\begin{proposition}\label{lem: lemma 4.1 in CS}
		Assume that $\Omega$ is a domain in $\RR^N$ and $H\in C^{1}(\mathbb{R}^N\setminus \{0\})$ is a Finsler norm.  Let $u$ be a weak solution to  \eqref{eq:general torsion problem}. Then, $u\leq 0$ a.e. in $\Omega$.
	\end{proposition} 
    \begin{proof}
        Let $\varphi = \max \{u,0\}\in W^{1,p}_{0}(\Omega)$.  Since $\varphi \in W^{1,p}_{0}(\Omega)$, it can be used  as a test function in \eqref{eq:def of weak sol} to conclude, via  \eqref{eq:inner product grad of norm with point}, that 
\begin{equation*}
        0\leq N\int_{\{u> 0\}} u(x)\,dx = -\int_{\{u> 0\}}  \nabla_{\xi}V(\nabla u(x))\cdot \nabla u(x)\,dx =  -\int_{\{u> 0\}} H^p(\nabla u(x))\,dx = -\int_{\Omega}H^p(\nabla \varphi)\,dx.
        \end{equation*}
         Thereby, $\nabla \varphi(x) = 0$ for a.e. $x\in \Omega$, whence the conclusion follows. 
    \end{proof}
    
    \begin{proposition}
        \label{lem:comparison for finsler p laplacian}
        Let $\Omega$ be a domain in $\mathbb R^N$ and let $H$ be a Finsler norm such that $H^2\in C^{2}_+\left(\RR^N\setminus \{0\}\right)$. Assume that the functions 
 $u_{1},u_{2}\in W^{1,p}(\Omega)$ satisfy:
     %
\begin{equation}\label{eq:problem for comparison}
            \begin{cases}
                -\Delta_{p}^{H} u_1\leq -\Delta_{p}^{H} u_{2}&\,\,\text{in}\,\,\Omega\\
                u_1\leq u_2&\,\,\text{on}\,\,\partial \Omega,
            \end{cases}
        \end{equation}
        in the weak sense.
        Then, $u_1\leq u_2$   a.e. in ${\Omega}$.
   \end{proposition}
   Proposition \ref{lem:comparison for finsler p laplacian} follows as a special case of
\cite[Theorem $1.2$]{Damas}.  We provide its easy proof for the reader's convenience. 
    \begin{proof} 
    The differential inequality in \eqref{eq:problem for comparison} amounts to:
    $$
    \int_\Omega (\nabla_\xi V(\nabla u_1)-\nabla_\xi V(\nabla u_2))\cdot\nabla\varphi\,dx\leq 0
    $$
    for every  $\varphi\in W_0^{1,p}(\Omega)$  such that $\varphi \geq 0$ a.e. in $\Omega$.
    Choose $\varphi=\max\{u_1-u_2, 0\}$, and notice that $\varphi\in W_0^{1,p}(\Omega)$,   by a standard property of Sobolev functions and the very definition of the boundary condition in the weak sense.
    We have that
    $$
    \int_\Omega (\nabla_\xi V(\nabla u_1)-\nabla_\xi V(\nabla u_2))\cdot\nabla\varphi\,dx=\int_D (\nabla_\xi V(\nabla u_1)-\nabla_\xi V(\nabla u_2))\cdot(\nabla u_1-\nabla u_2)\,dx\leq 0\,,
    $$
    where $D=\{x\in\Omega\,:\,u_1(x)>u_2(x)\}$. On the other hand,  the strict convexity of $V$ established in Lemma \ref{lem:ellipticity} implies that
 $$(\nabla_\xi V(\eta_1)-\nabla_\xi V(\eta_2))\cdot(\eta_1-\eta_2) > 0 \quad\text{if $\eta_1,\eta_2\in \RR^N$ and    $\eta_1 \neq \eta _2$}\,.$$ 
  Altogether, one deduces  that
$\nabla \varphi =0$ a.e. in $\Omega$, whence $\varphi =c$ for some $c\geq 0$. The boundary condition in \eqref{eq:problem for comparison} forces $c$ to agree with $0$. Hence, the conclusion follows.
%
 \end{proof}
    
    Given a   set $\Omega \subset \RR^N$, the anisotropic distance function to $\Omega$, associated with $H_0$, is denoted by $d_{\Omega}^{H_0}:\,\RR^N\rightarrow [0,\infty)$ and is defined as 
    \begin{equation}\label{def:anisotropic distance function}
        d_{\Omega}^{H_0}(x) = \inf_{z\in \Omega} H_{0}(z-x) \quad \text{for $x \in \RR^N$}.
    \end{equation}
    If $\Omega$ is  bounded, then the anisotropic diameter of $\Omega$ is given by
\begin{equation}\label{eq:anisotropic diameter}
        d_{H_0}(\Omega) = \sup_{x,y\in \Omega} H_{0}(x-y).
    \end{equation}
We also define the functions 
$\rho_{i}^{H_0}, \rho_{e}^{H_0}: \overline \Omega \to [0,d_{H_0}(\Omega)]$
as
    \begin{equation}\label{eq:int and ext radius}
        \rho_{i}^{H_0}(x) = \min_{y\in \partial \Omega} H_{0}\left(y-x\right)\quad \text{and}\quad \rho_{e}^{H_0}(x) = \max_{y\in \partial \Omega} H_{0}\left(y-x\right) \quad \text{for $x\in \overline \Omega$}.
    \end{equation}
    
    \begin{proposition}\label{prop:comparison and regularity for weak solutions}
   Assume that $\Omega$ is a  domain in $\RR^N$ such that $\partial \Omega \in C^1$ and $H$ is a Finsler norm such that
   $H^2\in  C^{2}_+\left(\RR^N\setminus\{0\}\right)$. 
    Let $u$ be a weak solution to the Dirichlet problem  \eqref{eq:general torsion problem}. 
    Then,
    \begin{equation}\label{eq:comparison for anisotropic p torsion}
        -\frac{1}{p'}\rho_e^{H_0}(x)^{p'}\leq u(x)\leq -\frac{1}{p'}\rho_i^{H_0}(x)^{p'} \quad \text{for  $x\in \overline{\Omega}$.}
    \end{equation}
    In particular, 
    \begin{equation}\label{eq:explicit bounds for torsion}
       \max_{x\in \overline{\Omega}}\frac{\rho_{i}^{H_0}(x)^{p'}}{p'}\leq \|u\|_{L^{\infty}(\Omega)} \leq \frac{d_{H_0}(\Omega)^{p'}}{p'}.
    \end{equation}
    \end{proposition}
	\begin{proof}
	    Given any $x\in \overline{\Omega}$, consider the functions $\alpha_{x},\beta_{x}:\RR^N\rightarrow \RR$ defined as
        \begin{equation*}
           \alpha_{x,i}(y)=\frac{ H_{0}^{p'}(y-x)-\rho_{i}^{H_0}(x)^{p'}}{p'} \quad \text{and}\quad \alpha_{x,e}(y)=\frac{ H_{0}^{p'}(y-x)-\rho_{e}^{H_0}(x)^{p'}}{p'} \quad \text{for $y\in \mathbb R^N$}.
        \end{equation*}
        As a consequence of Lemma \ref{lem:inversion lemma} and \eqref{eq:differentiability of dual norm}, 
        \begin{equation*}
             \Delta_{p}^{H}\alpha_{x,e} (y) =  \Delta_{p}^{H}\alpha_{x,i}(y) =   \div_{y}\left(y-x\right) =  N.
        \end{equation*}
        Since $H_{0}\in C^{1} (\RR^N\setminus\{0\})$ and $p>1$, we have that $\alpha_{x,e} \in W^{1,p}\left(\Omega\right)$ and $\alpha_{x,i} \in W^{1,p}_{0}\left(B_{\rho_{i}(x)}^{H_{0}}(x)\right)$.
        By Proposition~\ref{lem: lemma 4.1 in CS}, $u\leq 0$ a.e. in $\Omega$, and hence 
        \begin{equation*}
            \begin{cases}
                 \Delta_{p}^{H} u(y) =  \Delta_{p}^{H}\alpha_{x,i} (y)&\,\,\text{on}\,\, B_{\rho_{i}(x)}^{H_0}\left(x\right)\\
               \alpha_{x,i}\geq u,&\,\,\text{in}\,\, \partial B_{\rho_{i}(x)}^{H_0}\left(x\right).
            \end{cases}
        \end{equation*}
        Proposition~\ref{lem:comparison for finsler p laplacian} thus yields 
        $$
        u(y)\leq \frac{ H_{0}^{p'}(y-x)-\rho_{i}^{H_0}(x)^{p'}}{p'}\quad \text{for}\,\,y\in \overline{ B_{\rho_{i}(x)}^{H_0}\left(x\right)},
        $$
        whence, in particular, 
        \begin{equation}\label{eq:step 1 in comparison for torsion}
            u(x)\leq -\frac{\rho_{i}^{H_0}(x)^{p'}}{p'}.
        \end{equation}
        This establishes the second inequality in \eqref{eq:comparison for anisotropic p torsion}. As far as the first one is concerned, note that 
        \begin{equation*}
            \begin{cases}
                 \Delta_{p}^{H} u(y) =   \Delta_{p}^{H}\alpha_{x,e} (y),&\,\,\text{on}\,\, \Omega\\
               \alpha_{x,e}\leq u,&\,\,\text{on}\,\, \partial \Omega,
            \end{cases}
        \end{equation*}
        where the boundary condition has to be understood in the weak sense.
        Therefore, by Proposition~\ref{lem:comparison for finsler p laplacian}, 
         $$
        u(y)\geq \frac{ H_{0}^{p'}(y-x)-\rho_{e}^{H_0}(x)^{p'}}{p'}, \quad \text{for}\,\,y\in \overline{\Omega} ,
        $$
        whence, in particular, 
        \begin{equation}\label{eq:step 2 in comparison for torsion}
            u(x)\geq -\frac{\rho_{e}^{H_0}(x)^{p'}}{p'}.
        \end{equation}
        Equation 
        \eqref{eq:comparison for anisotropic p torsion} is fully proved.
        \\ Finally, since $\Omega$ is bounded, \eqref{eq:explicit bounds for torsion} is a direct consequence of \eqref{eq:comparison for anisotropic p torsion}.
        \end{proof}
        
        Now, let $\Omega$ to be a domain in $\mathbb R^N$ with  $\partial \Omega \in C^{2}$, and let $H$ be a Finsler norm such that
        $H^2\in C^{2}_+(\RR^N\setminus\{0\})$. The regularity assumption on 
 $\partial \Omega$ ensures that $\Omega$ satisfies a uniform Wulff sphere interior condition. Namely, there exists $r_{W} >0$, depending only on the $C^2$ regularity of $\partial \Omega$ and on the parameters $\lambda$, $\Lambda$ appearing \eqref{eq:ellipticity assumption on V}, such that for every $x\in \partial \Omega$, and every $0\leq r\leq r_{W}$ there exists $\overline{x}\in \Omega$ satisfying:
        \begin{equation}\label{eq:uniform interior Wulff sphere condition}
            B_{r}^{H_0}\left(\overline{x}\right)\subset \Omega \quad \text{and}\quad \partial B_{r}^{H_0}\left(\overline{x}\right)\cap \partial \Omega = \{x\}.
        \end{equation}
        This is a consequence of the fact that the classical uniform interior sphere condition is equivalent to the uniform interior Wulff sphere condition -- see \cite[Footnote $1$]{CRS}. The  uniform interior Wulff sphere condition  will allow us to exploit Proposition \ref{prop:comparison and regularity for weak solutions} to obtain a Hopf Lemma tailored for problem \eqref{eq:general torsion problem}, with explicit constants depending on $p$, the $C^2$ regularity of $\partial \Omega$, and  the parameters $\lambda$, $\Lambda$ appearing \eqref{eq:ellipticity assumption on V}. This is the content of the next lemma.  Let us mention that a  more general Hopf Lemma for quasilinear anisotropic elliptic equations is established 
        in \cite[Theorem $4.5$]{CRS},  but  such a generality is not needed for our purposes. 
 
\begin{lemma}\label{lem:Hopf type lemma for anisotropic torsion}
Assume that $\Omega \subset \RR^N$ is a domain with $\partial \Omega \in C^{2}$ and $H$ is a Finsler norm such that 
$H^2\in C^{2}_+(\RR^N\setminus \{0\})$.
    Let $u$ be the weak solution to the Dirichlet problem \eqref{eq:general torsion problem}.
    Then,
    \begin{equation}\label{Na_5}
        \min_{x\in\partial \Omega} \left|\nabla u(x)\right|\geq \sqrt{\frac{2}{\Lambda}} r_{W}^{\frac{1}{p-1}},
    \end{equation}
    where $r_W$ is the radius of the uniform interior Wulff sphere condition and $\Lambda$ is the constant appearing in~\eqref{eq:ellipticity assumption on V}.
\end{lemma}
 \begin{proof}
Given $x\in \partial \Omega$,  let $\overline{x}\in \Omega$ be such that
\begin{equation}\label{eq:interior Wulff sphere in Lemma 4.2}
    B_{r_W}^{H_0}\left(\overline{x}\right)\subset \Omega \quad \text{and}\quad \partial B_{r_W}^{H_0}\left(\overline{x}\right)\cap \partial \Omega = \{x\}. 
\end{equation}
    By Proposition~\ref{prop:comparison and regularity for weak solutions}, we have that
      \begin{equation}\label{eq:explicit lower bound for gradient on boundary step 1}
            \begin{split}
                \left|\nabla u (x)\right|&= \nabla u(x)\cdot \nu(x)  = -\lim_{t\to 0^+}\frac{u(x-t\nu(x))-u(x)}{t}\\
                &\geq \lim_{t\to 0^+}\frac{H_{0}^{p'}\left(x-\overline{x}\right)-H_{0}^{p'}\left(x-\overline{x}-t\nu(x)\right)}{p' t} = H_{0}^{p'-1}\left(x-\overline{x}\right) \nabla H_{0}\left(x-\overline{x}\right)\cdot\nu(x).
            \end{split}
        \end{equation}
         Owing to \eqref{eq:interior Wulff sphere in Lemma 4.2}, 
        $$
        \frac{\nabla H_{0}\left(x-\overline{x}\right)}{\left|\nabla H_{0}\left(x-\overline{x}\right)\right|} = \nu(x).
        $$
        Coupling this equality with \eqref{eq:explicit lower bound for gradient on boundary step 1},  and making use of \eqref{eq:interior Wulff sphere in Lemma 4.2} and \eqref{lemmagradients} yield: 
        \begin{equation}
            \begin{split}
                \left|\nabla u (x)\right|&\geq H_{0}^{p'-1}\left(x-\overline{x}\right)\left|\nabla H_{0}\left(x-\overline{x}\right)\right| \geq \sqrt{\frac{2}{\Lambda}}r_{W}^{p'-1}.
            \end{split}
        \end{equation}
       Hence, equation \eqref{Na_5} follows.
 \end{proof}

The following lemma provides us with a pointwise estimate for the 
solution to the Dirichlet problem \ref{eq:general torsion problem} via the  anisotropic distance function
$d_{\partial \Omega}^{H_{0}}$ from $\partial\Omega$.
 
\begin{lemma}\label{lem:growth estimate for u}
     Assume that $\Omega$ is a domain in $\RR^N$  such that $\partial \Omega \in C^{2}$ and $H$ is a Finsler norm such that 
$H^2\in C^{2}_+(\RR^N\setminus \{0\})$.
Let $u$ be the weak solution to the Dirichlet problem \eqref{eq:general torsion problem}. Then,
     \begin{equation}\label{NA_7}
         -u(x)\geq K_1\, d_{\partial \Omega}^{H_0}(x) \quad \text{for $x\in \overline \Omega$}.
     \end{equation}
Here, $K_1$ is a positive constant  which can be estimated from below by a constant dependent only on $N$, $p$, the constants $\lambda$ and $\Lambda$ appearing in \eqref{eq:ellipticity assumption on V}, the diameter of $\Om$ and the $C^{2}$ regularity of $\partial \Omega$.
\end{lemma}
\begin{proof}
    Since $\partial \Omega \in C^2$, there exists $\underline{\delta}>0$ depending  on the $C^2$ regularity of $\partial\Omega$, such that for any $x\in \{\overline{\Omega}:\,d_{\partial \Omega}^{H_0}(x)<\underline{\delta}\}$ there exists $x^T\in \partial \Omega$ such that
    \begin{equation}\label{eq:step 1 in growth estimate}
        x= x^T-|x-x^T|\nu\left(x^T\right).
    \end{equation}
    Here, $\nu(x^T)$ denotes the outward unit normal to $\partial \Omega$ at $x^T$.
     Thanks to this piece of information, one can deduce that, if    
    $$x\in \partial \Omega \quad \text{and}
\quad     0\leq t<\frac{\underline{\delta}}{\max_{\nu\in\mathbb{S}^{N-1}}H_0(\nu)},
    $$ 
 then    \begin{equation}\label{eq:step 2 in growth estimate}
        \begin{split}
            -u(x-t\nu(x))&= u(x)- u(x-t\nu(x)) = \int_{0}^{t}\nabla u(x-s\nu(x))\cdot \nu(x)\,ds\\
            &=\int_{0}^{t}\big[\left(\nabla u(x-s\nu(x))-\nabla u(x)\right)\cdot \nu(x)+ \nabla u(x)\cdot\nu(x) \big] \,ds\\
            &\geq  \int_{0}^{t}-\,\frac{\left|\nabla u(x-s\nu(x))-\nabla u(x)\right|}{|s\nu(x)|^{\alpha}}|s\nu(x)|^{\alpha} \,ds+t\,|\nabla u(x)|\\
            &\geq |\nabla u(x)|t-[\nabla u]_{C^{0,\alpha}(\overline{\Omega})}t^{1+\alpha}.
        \end{split}
    \end{equation}
    Notice that the chain \eqref{eq:step 2 in growth estimate} also relies on the 
 the facts that $u\in C^{1,\alpha}(\overline{\Omega})$,  $u(x)=0$, and $\nu(x)=\nabla u(x)/|\nabla u(x)|$.
    \\
    Set 
    $$
    \overline{\delta} = \min\left\{\sqrt{\frac{\lambda}{2}}\underline{\delta}, \left(\frac{\min_{x\in \partial\Omega}|\nabla u(x)|}{2[\nabla u]_{C^{0,\alpha}(\overline{\Omega})}}\right)^{1/\alpha}\right\} \quad \text{and}\quad \kappa = \frac{1}{2}\min_{x\in \partial\Omega}|\nabla u(x)|,
    $$
    where $\lambda$ is the parameter appearing in \eqref{eq:ellipticity assumption on V}.
   Equation \eqref{eq:step 2 in growth estimate} thus entails that  \begin{equation}\label{eq:growth near the boundary}
        -u(x-t\nu(x))\geq \kappa t \quad \text{if}\,\, 0\leq t< \overline{\delta} \,\,\text{and}\,\, x\in \partial \Omega.
    \end{equation}
 By Proposition \ref{prop:comparison and regularity for weak solutions},  
    \begin{equation*}
         -u(x) \geq \frac{1}{p'} \left(d_{\partial \Omega}^{H_{0}}(x)\right)^{p'} \quad \text{for $x\in \overline \Omega$.}
    \end{equation*}
    Therefore, if $d_{\partial \Omega}^{H_{0}}(x)\geq \sqrt{\frac{2}{\Lambda}}\overline{\delta}$, then
    $$
    -u(x)\geq \frac{1}{p'}\left(\frac{2}{\Lambda}\right)^{\frac{1}{2(p-1)}}\overline{\delta}^{\frac{1}{p-1}}d_{\partial \Omega}^{H_{0}}(x).
    $$ 
    On the other hand, if $d_{\partial \Omega}^{H_{0}}(x)< \sqrt{\frac{2}{\Lambda}}\overline{\delta}$, then from \eqref{eq:step 1 in growth estimate} and an application of \eqref{eq:growth near the boundary} 
    with $t = |x-x^T|$ it follows that 
    $$
    -u(x)\geq \kappa |x-x^T|\geq \kappa d_{\partial \Omega}(x).
    $$
    Owing to \eqref{eq:norm equivalency}, we deduce that
    $$
    -u(x)\geq \kappa |x-x^T| \geq \sqrt{\frac{\lambda}{2}} \kappa H_{0}(x^T-x)\geq \sqrt{\frac{\lambda}{2}}\kappa \,d_{\partial \Omega}^{H_0}(x).
    $$
    Altogether, 
    \begin{equation*}
    -u(x)\geq K_1\, d_{\partial \Omega}^{H_0}(x),
    \end{equation*}
    where
    $$
    K_1 =\min\left\{ \frac{1}{p'}\left(\frac{2}{\Lambda}\right)^{\frac{1}{2(p-1)}}\overline{\delta}^{\frac{1}{p-1}},\sqrt{\frac{\lambda}{2}}\kappa\right\}.
    $$
    Combining Proposition~\ref{regularity} and Lemma~\ref{lem:Hopf type lemma for anisotropic torsion}, one can show that $K_{1}$ is bounded from below by a constant depending only on $N$, $p$,  $\lambda$, $\Lambda$,  the diameter of $\Om$, and the $C^{2}$ regularity of $\partial \Omega$.
\end{proof}
We conclude this section with a bound for the distance from $\partial \Omega$ of the critical set
    \begin{align}\label{critical}
               \mathcal{C} = \left\{x\in \overline{\Omega}:\, \nabla u(x) = 0\right\} 
           \end{align}
            of the solution  $u$ to the Dirichlet problem \eqref{eq:general torsion problem}. 

        \begin{lemma}\label{lem:good level sets}
           Assume that $\Omega$ is a domain in $\RR^N$ such that $\partial \Omega \in C^{2}$ and $H$ is a Finsler norm such that 
$H^2\in C^{2}_+(\RR^N\setminus \{0\})$.
  Then, there exists $\eps_0>0$ depending only on $N$, $p$, the constants $\lambda$ and $\Lambda$ appearing in \eqref{eq:ellipticity assumption on V}, and the $C^2$ regularity of $\partial \Omega$, such that, for the weak solution $u$ to the Dirichlet problem \eqref{eq:general torsion problem}, 
             \begin{equation}\label{eq:controling the sub-level sets}
                 \{x\in \Omega:\,u(x)\geq-\eps\} \subseteq \left\{x\in\Omega:\,d_{\partial\Omega}(x)\leq\frac{\sqrt{\Lambda}}{\sqrt{2} K_{1}}\eps\right\} \subset \Omega \setminus \mathcal{C}
             \end{equation}
             for $0<\eps \leq \eps_0$. Here,
           $K_1$ denotes the constant  appearing in \eqref{NA_7}.
        In particular,
             \begin{equation}\label{eq:location of critical set}
                 \dist\left(\partial \Omega,\mathcal{C}\right) \geq \frac{\sqrt{\Lambda}}{\sqrt{2} K_1}\eps_0.
             \end{equation}
            \end{lemma}
        \begin{proof}
            Set
    \begin{equation}
        \overline{\eps}_{0} = -\max\Big\{u(x):x\in \mathcal{C}\Big\}.
    \end{equation}
    Owing to Lemma \ref{lem:Hopf type lemma for anisotropic torsion},  $\overline{\eps}_{0}>0$. Assume that $x\in \Big\{z\in\Omega:\, u(z)=-\overline{\eps}_0\Big\}\cap\mathcal{C}$ and  let $\overline{x}\in\partial\Omega$ be such that $d_{\partial \Omega}^{H_0}(x)= H_{0}(\overline{x}-x)$. One has that
    \begin{equation*}
    \begin{split}
       \min_{y\in\partial \Omega}\left|\nabla u(y)\right|&\leq \left|\nabla u\left(\overline{x}\right)\right|=\frac{\left|\nabla u\left(\overline{x}\right)-\nabla u\left(x\right)\right|}{\left|x-\overline{x}\right|^{\alpha}}\left|x-\overline{x}\right|^{\alpha} \leq \left[\nabla u\right]_{C^{0,\alpha}(\overline{\Omega})}\left|x-\overline{x}\right|^{\alpha}\\
       &\leq \left(\frac{\Lambda}{2}\right)^{\alpha/2} \left[\nabla u\right]_{C^{0,\alpha}(\overline{\Omega})}H_{0}\left(\overline{x}-x\right)^{\alpha},
       \end{split}
    \end{equation*}
    where the last inequality rests on \eqref{eq:norm equivalency}.
    Thanks to the choice of $\overline{x}$, the inequality \eqref{NA_7} implies that 
    \begin{equation*}
        \overline{\eps}_0 = -u(x)\geq K_{1}\, d_{\partial \Omega}^{H_0}(x)\geq  \frac{\sqrt{\Lambda}}{\sqrt{2}}K_{1}\left[\frac{\min_{y\in\partial \Omega}\left|\nabla u(y)\right|}{\left[\nabla u\right]_{C^{0,\alpha}(\overline{\Omega})}}\right]^{1/\alpha}.
    \end{equation*}
       Now set 
    \begin{equation}\label{eq:def of eps}
    \eps_{0}' = \frac{\sqrt{2}K_1}{\sqrt{\Lambda} \|\nabla u\|_{L^{\infty}}} \overline{\eps}_{0}.
    \end{equation}
Owing to Proposition \ref{regularity} and Lemma \ref{lem:Hopf type lemma for anisotropic torsion}, there exists a constant $\eps_{0}$, depending on the quantities specified in the statement, such that $\eps_0'\geq \eps_{0}$. 
 Assume that $0<\eps< \eps_0$, whence, in particular, $0<\eps< \eps_0'$.
Define the set $$\widetilde{\Omega}_{\eps}= \{ x \in \Omega:\, u(x)\geq -\eps\}.$$
    Thanks to Lemma \ref{lem:growth estimate for u} and \eqref{eq:norm equivalency}, 
    \begin{equation*}
        \tilde{\Omega}_{\eps}\subseteq \left\{x\in\Omega:\,\dist_{\partial\Omega}(x)\leq\frac{\sqrt{\Lambda}}{\sqrt{2} K_1}\eps\right\}.
    \end{equation*}
    We claim that  $\left\{x\in\Omega:\,d_{\partial\Omega}(x)\leq\frac{\sqrt{\Lambda}}{\sqrt{2} K_1}\eps\right\}\cap \mathcal C=\emptyset$. To see this, assume, by contradiction, that there exists $x_{0}\in \left\{x\in\Omega:\,d_{\partial\Omega}(x)\leq \frac{\sqrt{\Lambda}}{\sqrt{2} K_1}\eps\right\}$ such that $\nabla u(x_{0})=0$. Let $x_{0}^T\in \partial \Omega$ be such that $d_{\partial \Omega}(x_0) = \left|x_{0}-x^{T}_{0}\right|$.
    The definitions of $\eps_{0}'$ and $\overline{\eps}_0$ imply that
    \begin{equation*}
        \begin{split}
            \overline{\eps}_{0}&\leq -u(x_0) = u(x_{0}^T)-u(x_0)\leq \|\nabla u\|_{L^{\infty}(\Omega)}\left|x_{0}-x^{T}_{0}\right| \leq \|\nabla u\|_{L^{\infty}(\Omega)}\frac{\sqrt{\Lambda}}{\sqrt{2} K_1}\eps <\overline{\eps}_{0},
        \end{split}
    \end{equation*}
  a contradiction. The proof of \eqref{eq:controling the sub-level sets} is complete.
    \\
     The inequality \eqref{eq:location of critical set} is a consequence of \eqref{eq:controling the sub-level sets}.
        \end{proof}

\section{An anisotropic integral identity and a proof of Theorem \ref{cor:Anisotropic Overdetermined Problem}}\label{section:fundamental identity and rigidity}

A key step in our approach to Theorem \ref{thm:closeness to one ball} is an integral identity, of possible independent interest, for the weak solution $u$ to the Dirichlet problem \eqref{eq:general torsion problem}. This is the content of the following result. In its statement and in what follows, we set
 \begin{align}\label{W}
      W= \nabla\left(\nabla_{\xi}V(\nabla u)\right) \quad \text{in $\Omega$.}
 \end{align}
Notice that
$$\nabla_{\xi}V(\nabla u)= H(\nabla u)^{p-1}\nabla_{\xi}H(\nabla u),$$ the expression under divergence in the definition \eqref{aug1}.
Hence, 
$$
\Delta_p^Hu=\div(\nabla_{\xi}V(\nabla u))={\rm tr}\,W\,.
$$
 \begin{theorem}\label{thm:Integral Identity Anisotropic Problem}
	Assume that $\Omega$ is a  domain in $\mathbb R^N$ such that $\partial \Omega \in C^{2}$ and $H$ is a Finsler norm such that 
$H^2\in C^{2}_+(\RR^N\setminus \{0\})$.
        Let $u$ be the weak solution to the Dirichlet problem \eqref{eq:general torsion problem}. Then,  
		\begin{equation}\label{eq:Integral Identity for Anisotropic Problem}
			\int_{\Om} (-u)\left({\rm tr}\left(W^2\right)-\frac{({\rm tr}\,W)^2}{N}\right)\,dx = (p-1)\int_{\partial \Om}\left(V(\nabla u)-\mu\right)\big(\nabla_{\xi}V(\nabla u)-(x +z)\big) \cdot \nu   \, d\mathcal{H}^{N-1}(x)
		\end{equation}
        for every $\mu\in \mathbb{R}$ and $z\in \RR^N$. 
	\end{theorem}
   The identity~\eqref{eq:Integral Identity for Anisotropic Problem} extends a result from \cite[Theorem 2.1]{MP_IUMJ} to the anisotropic realm. 
In particular, Theorem~\ref{cor:Anisotropic Overdetermined Problem} will be deduced as a straightforward consequence of the identity~\eqref{eq:Integral Identity for Anisotropic Problem} and of a generalization of Newton's inequality for matrices. 
We point out that, under the assumptions of Theorem \ref{thm:Integral Identity Anisotropic Problem}, the weak solution $u$ to the Dirichlet problem~\eqref{eq:general torsion problem} enjoys the necessary regularity properties for the two sides of the identity \eqref{eq:Integral Identity for Anisotropic Problem} to be well defined. 
See Proposition \ref{regularity} in this connection.

In preparation for the  proof of Theorem \ref{thm:Integral Identity Anisotropic Problem}, we collect a few technical result.

\begin{lemmaalph}[Lemma $3.4$,  \cite{DMMN}]\label{lem: lemma 3.4 in DMMN}
    Assume that $\Omega$  is a   domain in $\RR^N$ such that $\partial \Omega \in C^2$ and  $F\in W^{1,2}\left(\Omega;\,\RR^N\right)$ is  such that $\div F = c$ for some  $c\in \mathbb R$. Let $S: \Omega \to \RR^N$ be the vector field defined as
        $$
        S = \left(\div F \right) F - \left(\nabla F\right) F.
        $$
        Then $S\in L^{1}\left(\Omega;\,\RR^N\right)$, 
         $\div S \in L^{1}\left(\Omega\right)$, and 
        $$
        \div S = \left(\div F\right)^2 - {\rm tr}\big( (\nabla F)^2\big) \quad \text{a.e. in $\Omega$}.
        $$
    \end{lemmaalph}

\begin{lemma}\label{lem:extra regularity}
    Assume that $\Omega$ is domain in $\RR^N$ such that $\partial \Omega \in C^2$ and $H$ is a Finsler norm such that $H^{2}\in C^{2}_{+}(\RR^N\setminus\{0\})$. 
        Let $u$ be the weak solution to the Dirichlet problem \eqref{eq:general torsion problem}. Then, 
        \begin{equation}\label{NA_10}
            V(\nabla u)\in W^{1,2}(\Om) \quad \text{and}\quad \big(\nabla u\cdot(x+z)\big)\nabla_{\xi}V(\nabla u)\in W^{1,2}(\Om)
        \end{equation}
        for every $z\in \RR^N$.
\end{lemma}
\begin{proof}
Observe that
$H^{p-1}(\nabla u) = H_{0}\left(\nabla_{\xi}V(\nabla u)\right)$. 
By Proposition \ref{regularity}, $\nabla_{\xi}V(\nabla u) \in W^{1,2}(\Omega)$ and $H_0$ is a Lipschitz continuous function. Hence,  a result from \cite[Section 2]{MaMi} on the composition of Sobolev vector-valued functions 
implies 
 that $H^{p-1}(\nabla u)\in W^{1,2}(\Omega)$ as well. Since $V(\nabla u)=\frac {1}{p}\big(H^{p-1}(\nabla u)\big)^{p'}$, the function $V(\nabla u)$ can therefore be expressed as the composition of a function from $W^{1,2}(\Omega)$ with the locally Lipschitz continuous function $t^{p'}$. A standard result on the composition of real-valued Sobolev functions tells us that $V(\nabla u)\in W^{1,2}(\Omega)$. 
 \\ As for the second inclusion in \eqref{NA_10},  consider the function
$\Psi:\Om\times \RR^N\rightarrow \RR^N$ given by 
    $$
    \Psi(x,\zeta) = \big(\left(x+z\right)\cdot \nabla V_{0}(\zeta)\big)\zeta,
    $$
    where $V_0$ is the function 
    defined by \eqref{V0}. We have that,  $\Psi(x,\cdot)\in C^{1}(\RR^N)$ for every $x\in \Omega$. 
    To verify this assertion, note that since $V_{0}\in C^{2}(\RR^N\setminus\{0\})$ and $V_{0}$ is $p'-$positively homogeneous, the function $\Psi(x,\cdot)$ is~$p'$-positively homogeneous and $\Psi(x,\cdot)\in C^{1}(\RR^N\setminus\{0\})$. Thereby, $\nabla_{\zeta}\Psi(x,\cdot)$ is~$(p'-1)-$ homogeneous. As a consequence, $\Psi(x,\cdot)\in C^{1}(\RR^N)$,  and hence $\Psi$ is locally Lipschitz continuous in $\Omega \times \RR^N$.\\
    By Lemma~\ref{lem:inversion lemma},   
    $$
    \big(\left( x+z\right)\cdot \nabla u\big)\nabla_{\xi}V(\nabla u) = \Psi(x,\nabla_{\xi}V(\nabla u)) \quad \text{for}\quad x\in\Om.
    $$
Therefore, $\big(\left( x+z\right)\cdot \nabla u\big)\nabla_{\xi}V(\nabla u)$ is the composition of the function $\nabla_{\xi}V(\nabla u) \in W^{1,2}(\Omega)$
with a locally Lipschitz continuous in $\Omega \times \RR^N$ to which the results of \cite[Section 2]{MaMi} apply. As a consequence, $\big(\left( x+z\right)\cdot \nabla u\big)\nabla_{\xi}V(\nabla u)\in W^{1,2}(\Omega)$.
\end{proof}

The  Pohozaev-type identity for the solution to the Dirichlet problem \eqref{eq:general torsion problem} stated in Proposition \ref{lem:lemma 3.2 in BC} below is another tool needed in the proof of \ref{thm:Integral Identity Anisotropic Problem}.
    It can be easily deduced via a scaling argument from \cite[Lemma $3.2$]{BC}. 
     Here, we offer a more direct proof, which, thanks to the recent regularity result of \cite[Theorem $2.4$]{ACCFM} recalled in Proposition \ref{regularity}, Part (ii), does not require the approximation arguments exploited in \cite{BC}.
    
    \begin{propalph}\label{lem:lemma 3.2 in BC}
		Assume that $\Omega$ is domain in $\RR^N$ such that $\partial \Omega \in C^2$ and $H$ is a Finsler norm such that 
$H^2\in C^{2}_+(\RR^N\setminus \{0\})$.
        Let $u$ be the weak solution to the Dirichlet problem \eqref{eq:general torsion problem}. Then,   
		\begin{equation}\label{eq: identity for int of u}
			\left(N^2+N-\frac{N^2}{p}\right) \int_{\Omega} u\,dx = (1-p)\int_{\partial \Omega} V(\nabla u) \left(x+z\right)\cdot \nu \, d\mathcal{H}^{N-1}(x)
		\end{equation}
        for every $z\in \RR^N$.
	\end{propalph}
	 \begin{proof}
    By Proposition \ref{regularity}, $\nabla_{\xi}V(\nabla u)\in W^{1,2}(\Omega)\cap L^{\infty}(\Om)$. Therefore,
   \begin{equation*}
\div\left(\nabla_{\xi}V(\nabla u\right) = N\quad \text{a.e. in }\,\, x\in\Omega.
   \end{equation*}
    As a consequence, the following chain holds:
        \begin{equation}\label{eq:step 1 in Pohozaev type}
            \begin{split}
                N^2\int_{\Omega} u\,dx&= N\int_{\Omega}\div\left(x+z\right)u\,dx =- N\int_{\Omega} \left(x+z\right)\cdot\nabla u \,dx\\
                &= -\int_{\Omega} \div\left(\nabla_{\xi}V(\nabla u)\right) \left( x+z\right)\cdot \nabla u  \,dx\\
                &=- \int_{\Omega}  \Big[\div\Big(\nabla_{\xi}V(\nabla u)(\left( x+z\right)\cdot \nabla u)\Big) -   \nabla_{\xi}V(\nabla u)\cdot \Big(\nabla u + \nabla^2 u\, \left(x+z\right)\Big) \Big]\,dx\\
                &= -\int_{\partial \Omega} \Big(\left( x+z\right)\cdot \nabla u\Big)  \nabla_{\xi}V(\nabla u)\cdot \nu \,d\mathcal{H}^{N-1}(x)+\int_{\Omega}\nabla_{\xi}V(\nabla u)\cdot \Big(\nabla u + \nabla^2 u \,\left(x+z\right)\Big) \,dx.
            \end{split}
        \end{equation}
        Observe that the application 
of the divergence theorem in the last equality is legitimate,  thanks to Lemma~\ref{lem:extra regularity}.
        \\ As 
 $\nu(x) =  \frac{\nabla u(x)}{|\nabla u(x)|}$ on $\partial \Omega$,  from \eqref{eq:inner product grad of norm with point} we deduce that
\begin{equation}\label{eq:step 2 in Pohozaev type}
            \int_{\partial \Omega} \big(\left( x+z\right)\cdot \nabla u\big)  \nabla_{\xi}V(\nabla u)\cdot \nu\,d\mathcal{H}^{N-1}(x) = p \int_{\partial \Omega} V(\nabla u)\left( x+z\right)\cdot\nu\,d\mathcal{H}^{N-1}(x). 
        \end{equation}

       Thanks to \eqref{eq:inner product grad of norm with point} and the divergence theorem, the following chain holds:
        \begin{equation}\label{eq:step 3 in Pohozaev type}
            \begin{split}
                \int_{\Omega}\nabla_{\xi}V(\nabla u)\cdot \big(\nabla u + \nabla^2 u\, \left(x+z\right)\big) \,dx &= p \int_{\Omega}V(\nabla u)\,dx +\int_{\Omega}    \nabla^2 u \,\left(x+z\right)\cdot \nabla_{\xi}V(\nabla u) \,dx\\
                &=p \int_{\Omega}V(\nabla u)\,dx +\int_{\Omega} \nabla\left(V(\nabla u)\right)\cdot\left(x+z\right) \,dx\\
                &=p \int_{\Omega}V(\nabla u)\,dx +\int_{\Omega}\big[\div\big(V(\nabla u)\left(x+z\right)\big) - NV(\nabla u)\big]\,dx\\
                &= (p-N)\int_{\Omega} V(\nabla u)\,dx +\int_{\partial \Omega} V(\nabla u)\left( x+z\right)\cdot \nu \,d\mathcal{H}^{N-1}(x).
            \end{split}
        \end{equation}
The inclusion  $V(\nabla u)\in W^{1,2}(\Om)$, guaranteed 
by
Lemma~\ref{lem:extra regularity},
substantiates the derivation  of the last inequality via the divergence theorem.
\\    Combining \eqref{eq:step 1 in Pohozaev type}, \eqref{eq:step 2 in Pohozaev type} and \eqref{eq:step 3 in Pohozaev type} yields:
        \begin{equation}\label{NA_12}
            N^2\int_{\Omega} u\,dx = (1-p)\int_{\partial \Omega} V(\nabla u)\left( x+z\right)\cdot \nu\,d\mathcal{H}^{N-1}(x) + (p-N)\int_{\Omega} V(\nabla u)\,dx.
        \end{equation}
     On the other hand, thanks to \eqref{eq:def of weak sol}, 
    \begin{equation}\label{NA_11}
            \int_{\Omega} V(\nabla u)\,dx = -\frac{N}{p}\int_{\Omega} u \,dx.
        \end{equation}
           The equality \eqref{eq: identity for int of u}
        follows from \eqref{NA_12} and \eqref{NA_11}.
	\end{proof}

    \begin{proof}[Proof of Theorem \ref{thm:Integral Identity Anisotropic Problem}]
 By Proposition \ref{regularity}, we have that $u\in C^{1,\alpha}(\overline \Omega)$ for some $\alpha \in (0,1)$ and $\nabla_{\xi}V(\nabla u)\in W^{1,2}(\Omega)$. Moreover, owing to \cite[Corollary $1.7$]{ACF}, 
 the critical set $\mathcal{C}$ of $u$, defined by \eqref{critical},
 satisfies $\left|\mathcal{C}\right|=0$.  
        On the other hand, by\cite[Chapter $4$, Theorem $5.2$]{LU}, we have that $u\in W^{2,2}_{\text{loc}}(\Omega\setminus \mathcal{C})$.
        Thus, as the function $\nabla_\xi V$
is locally Lipschitz continuous, a result from \cite[Section 2]{MaMi} on the composition of vector-valued Sobolev functions ensures that the function $W$ given by \eqref{W} obeys
\begin{align} \label{chain}
W= \nabla_{\xi}^2 V(\nabla u)\nabla^2 u \quad \text{ a.e. in $\Omega$}.        
\end{align} 
      Owing to Lemma \ref{lem: lemma 3.4 in DMMN}, the vector field $S: \Omega \to \RR^N$ defined as 
      $$S = N \nabla_{\xi}V(\nabla u) - W \nabla_{\xi}V(\nabla u),$$  is such that 
      $S\in L^{1}(\Omega)$. Moreover,
        \begin{equation*}
           \div S = \left(\div \nabla_{\xi}V(\nabla u)\right)^2- \tr\left(W^2\right) = N^2- \tr\left(W^2\right) \in L^{1}\left(\Omega\right).
        \end{equation*}
 Since $u\in C^1(\overline \Omega)$,  $u=0$ on $\partial \Omega$,  
         $S\in L^{1}(\Omega)$ and  $\div S\in L^{1}(\Omega)$, a version of the divergence theorem --  see \cite[Theorem 2.2]{ChFr} -- ensures that
         $$
         -\int_{\Omega} u \div S = \int_{\Omega}  \nabla u\cdot S \,dx. 
         $$
Hence, the following chain holds: 
    \begin{equation}\label{eq:step 1 in identity}
        \begin{split}
                &\int_{\Omega}u\left(\tr\left(W^2\right)-\frac{\tr(W)^2}{N}\right)\,dx = \int_{\Omega} u \left(-\div S + N^2-N\right)\,dx\\
                &= \int_{\Omega} \nabla u\cdot S \,dx + (N^2-N)\int_{\Omega} u\,dx\\
                &= \int_{\Omega} N \nabla u\cdot \nabla_{\xi}V(\nabla u) - \left(W \nabla_{\xi}V(\nabla u)\right)\cdot\nabla u \,dx +(N^2-N)\int_{\Omega} u\,dx.
        \end{split}
    \end{equation} 
        By the homogeneity of $V$, 
        \begin{align}\label{sep2}
                  \left(W \nabla_{\xi}V(\nabla u)\right)\cdot\nabla u &=  \left(\nabla^{2}_{\xi}V(\nabla u)\nabla^2 u \nabla_{\xi}V(\nabla u)\right)\cdot\nabla u 
                  \\ \nonumber & =  \big(\nabla^2 u \nabla_{\xi}V(\nabla u)\big)\cdot \big( \nabla_{\xi}^{2}V(\nabla u)\nabla u\big) \\ \nonumber
               \nonumber &= (p-1)\big(\nabla^{2} u \nabla_{\xi}V(\nabla u)\big)\cdot \nabla_{\xi}V(\nabla u)
               \\ \nonumber & = (p-1)\big(\nabla\left( V(\nabla u)\right)\big)\cdot \nabla_{\xi}V(\nabla u)
\quad \text{a.e. in $\Omega$.}           
        \end{align}
By Lemma~\ref{lem:extra regularity},  $V(\nabla u)\in W^{1,2}(\Om)$, and hence $V(\nabla u)\nabla_{\xi}V(\nabla u)\in W^{1,2}(\Om)$. Therefore
\begin{align}
    \label{sep1}
    \div \big(V(\nabla u)\nabla_{\xi}V(\nabla u)\big) \in L^1(\Omega).
\end{align}
The use of \eqref{sep2} and \eqref{sep1} in \eqref{eq:step 1 in identity}, in combination with the homogeneity of $V$ and the divergence theorem, yield the following chain:
         \begin{equation}
            \begin{split}
                &\int_{\Omega}u\left(\tr\left(W^2\right)-\frac{\tr(W)^2}{N}\right)\,dx =Np\int_{\Omega} V(\nabla u)\,dx +N(p-1)\int_{\Omega} V(\nabla u)\,dx\\
                &-(p-1)\int_{\Omega}\div\Big(V(\nabla u)\nabla_{\xi}V(\nabla u)\Big)\,dx+ (N^2-N)\int_{\Omega}u\,dx\\
                &=\left(Np+N(p-1)\right)\int_{\Omega}V(\nabla u)\,dx -(p-1)\int_{\partial\Omega} V(\nabla u)\nabla_{\xi}V(\nabla u)\cdot\nu\,d\mathcal{H}^{N-1}+(N^2-N)\int_{\Omega} u\,dx\\
                &= -\left(N^2+N-\frac{N^2}{p}\right)\int_{\Omega}u\,dx -(p-1)\int_{\partial\Omega} V(\nabla u)\nabla_{\xi}V(\nabla u)\cdot\nu\,d\mathcal{H}^{N-1}.
            \end{split}
        \end{equation}
       Note that  the last equality holds thanks to  the identity 
        $$
        N\int_{\Omega}V(\nabla u)\,dx = -\frac{N^2}{p}\int_{\Omega} u\,dx,
        $$
        which follows via the use of the solution $u$ as a test function in the weak formulation of the problem \eqref{eq:general torsion problem}. Hence,  we conclude from Proposition \ref{lem:lemma 3.2 in BC} that 
        \begin{equation}\label{eq:step 2 in identity}
            \int_{\Omega}u\left(\tr(W^2)-\frac{\tr(W)^2}{N}\right)\,dx = -(p-1)\int_{\partial\Omega}V(\nabla u) \big(\nabla_{\xi}V(\nabla u)-(x+z)\big)\cdot \nu  \,d\mathcal{H}^{N-1}.
        \end{equation}
        Finally, from \eqref{eq:general torsion problem} and the divergence theorem one deduces that
		\begin{equation*}
			\int_{\partial\Om}   \left(x+z\right)\cdot \nu \,d\mathcal{H}^{N-1} = \int_{\Om} N \,dx =  \int_{\Om} \div\left(\nabla_{\xi}V(\nabla u)\right)\,dx = \int_{\partial \Om}  \nabla_{\xi}V(\nabla u)\cdot \nu  \, d\mathcal{H}^{N-1}.
		\end{equation*}
		Combining the last equation with \eqref{eq:step 2 in identity} yields \eqref{eq:Integral Identity for Anisotropic Problem}.
    \end{proof}
    
    \begin{proof}[Proof of Theorem \ref{cor:Anisotropic Overdetermined Problem}]
Assume that $\Omega = B_{r}^{H_0}({x_0})$ for some ${x_0}\in\RR^N$ and $r>0$, and that $u$ is given by
        \begin{equation}\label{eq:model solution'}
u(x)
=
\frac{
H_{0}(x-x_0)^{p'}
-r^{p'}}
{p'}
\qquad
\text{for $x\in B_r^{H_{0}}(x_0)$.}
\end{equation}
      Owing to the assumption that $H^2\in C^{2}_{+}(\RR^N\setminus\{0\})$, we have that $B_{1}^{H}(0)$ is uniformly convex, and therefore $H_{0}\in C^{1}\left(\RR^N\setminus\{0\}\right)$. Since $H_0$ is positively $1-$homogeneous, it hence  follows that $H_{0}^{p'}\in C^{1}(\RR^N)$.\newline
      Thereby, 
         \begin{equation*}
             \nabla u(x) =   H_{0}^{\frac{1}{p-1}}(x-{x_0})\nabla H_{0}(x-{x_0}) \quad \text{for $x\in B_{r}^{H_0}({x_0})$,}
         \end{equation*}
         and, by Lemma \ref{lem:ellipticity} and \eqref{eq:derivative of norm}, one has that
         \begin{equation*}
             \nabla_{\xi}V(\nabla u) = H^{p-1}\left(H_{0}^{\frac{1}{p-1}}(x-{x_0})\nabla H_{0}(x-{x_0})\right) \nabla_{\xi} H\left( H_{0}^{\frac{1}{p-1}}(x-{x_0})\nabla H_{0}(x-{x_0})\right) =  x-{x_0}.
         \end{equation*}
        As a consequence
        $$
        \div\left(\nabla_{\xi} V\left(\nabla u\right)\right) = N.
        $$
        Clearly, $u = 0$ on  $\partial B_{r}^{H_0}({x_0})$. From \eqref{eq:property 1 grad of norms} it follows  that   
        $$
        H\left(\nabla u(x)\right) =  H_{0}^{\frac{1}{p-1}}\left(x-{x_0}\right) = r^{\frac{1}{p-1}} \quad \text{for $x\in \partial B_{r}^{H_0}({x_0})$.}
        $$
       Thus, $u$ is a weak solution to the overdetermined problem  
        \eqref{aug5}.
        \\
        Next, assume that $u\in W^{1,p}_{0}(\Omega)$ is a weak solution of \eqref{aug5}. 
        An application of Theorem \ref{thm:Integral Identity Anisotropic Problem} with $\mu =c^{p}$ yields:
        \begin{equation}\label{eq:step 1 in rigidity}
            \int_{\Omega}(-u)\left(\tr\left(W^2\right)-\frac{(\tr\, W)^2}{N}\right)\,dx = 0.
        \end{equation}
       Thanks to \eqref{eq:comparison for anisotropic p torsion}, we have that $u<0$ in $\Omega$. Hence, by Lemma \ref{lem:lemma 3.2 in CS}
 and \eqref{eq:step 1 in rigidity} we  conclude that 
        $$ W(x) = I\quad \text{for a.e.}\quad x\in \Omega.$$
        The definition of $W$ ensures  that there exists ${x_0}\in \RR^N$ such that 
        \begin{equation*}
            \nabla_{\xi}V(\nabla u(x)) = x-{x_0}\quad \text{for a.e.} \quad x\in \Omega.
        \end{equation*}
      On the other hand, Lemma \ref{lem:ellipticity} implies that 
        \begin{equation*}
            \nabla u(x) =  H_{0}^{\frac{1}{p-1}}(x-{x_0})\nabla H_{0}(x-{x_0}) \quad \text{for a.e.}\,\, x\in \Omega. 
        \end{equation*}
        Thus, there exists a constant $r$ such that 
        \begin{equation*}
            \begin{split}
                u(x) = \frac{H_{0}^{p'}(x-{x_0})-r^{p'}}{p'}\quad \text{for } \,\, x\in \Omega.
            \end{split}
        \end{equation*}
        The Dirichlet boundary condition then implies that $\Omega = B_{r}^{H_0}({x_0})$, and therefore
        \begin{equation*}
            H(\nabla u(x)) = H_{0}^{\frac{1}{p-1}}(x-{x_0}) = r^{\frac{1}{p-1}} \quad \text{  for $x\in \partial \Omega$.}
        \end{equation*}
        In particular,  $r = c^{p-1}$.
    \end{proof}
    

\section{Proof of  Theorem \ref{thm:closeness to one ball}}\label{sec:proof of main stability results}    
    Crucial ingredients for the proof of  Theorem \ref{thm:closeness to one ball} are the bounds for the deviation of the stress field  $\nabla_{\xi}V(\nabla u)$ associated with the solution to the Dirichlet problem \eqref{eq:general torsion problem} from a (translation of) the identity map provided by the following result.
    {\color{black} 
    \begin{theorem}\label{thm:Main stability result}
        Let $\Omega\subset \RR^N$ be a bounded domain such that $\partial \Omega \in C^{2}$. Assume that $H$ is a Finsler norm such that $H\in C^{2,\gamma}\left(\RR^N\setminus \{0\}\right)$  for some $\gamma\in(0,1)$   and $H^{2}\in C^{2}_{+}(\RR^N\setminus\{0\})$.
       Let $u$ be the weak solution to the Dirichlet problem \eqref{eq:general torsion problem}. 
        Then, there exists $x_0 \in \mathbb R^n$ such that
        \begin{equation}\label{eq:weighted trace ineq}
          \left\|\nabla_{\xi}V(\nabla u)-(x-x_0)\right\|_{L^{2}(\partial\Om)}^{2}
            \leq C \int_{\Om}(-u)\left[\tr(W^2)-\frac{\tr(W)^2}{N}\right]dx
        \end{equation}
        and
        \begin{equation}\label{eq:L2 to L2 stability}
     \left\|\nabla_{\xi}V(\nabla u) - (x-x_0)\right\|_{L^{2}(\partial\Om)}\leq C
            \left\|H(\nabla u)-\mu\right\|_{L^{2}(\partial\Om)}
            \quad \text{for every $\mu\in \RR$,}
        \end{equation}
       for  some constant $C$ depending on $N$, $p$, the constants  $\lambda$ and $\Lambda$ appearing in \eqref{eq:ellipticity assumption on V}, $\gamma$, $\|H\|_{C^{2,\gamma}(\mathbb{S}^{N-1})}$, the diameter of $\Omega$, and the $C^{2}$ regularity of $\partial \Omega$.
    \end{theorem}
    Theorem \ref{thm:Main stability result} relies on Theorem~\ref{thm:Integral Identity Anisotropic Problem} and a  trace  inequality, weighted by the distance from the boundary, for divergence-free vector fields whose gradient satisfies and additional structure condition. The relevant inequality is subject of the following theorem, whose statement involves sets of the form 
    \begin{equation*}
        \Om_{s} = \left\{x\in\Om:\,d_{\Om}(x)<s\right\},
    \end{equation*}
    where  $s>0$.

    \begin{theorem}\label{thm:weighted trace poincare}
    Let $\Om\subset \RR^N$ be a bounded domain with $\partial \Om\in C^{2}$. Assume that the symmetric matrix-valued field $M: \overline{\Om_{s_{0}}} \to \mathbb R^{N\times N}$ is such that $M\in C^{0,\gamma}(\overline{\Om_{s_{0}}})$ for some $\gamma\in(0,1]$ and $s_{0}>0)$, and
\begin{equation}\label{eq:assumption on A}
    \tilde{\lambda}|\xi|^2\leq M(x)\xi\cdot \xi\leq \tilde{\Lambda}|\xi|^{2}\quad \text{for }\,\, \xi\in \RR^N \text{and}\,\, x\in \overline{\Om}_{s_{0}},
    \end{equation}
    for some $0<\tilde{\lambda}\leq \tilde{\Lambda}$.
    \\
    Then, there exists a  constant $C$, depending on $N$, $s_0$, $\tilde{\lambda}$, $\tilde{\Lambda}$, $\gamma$, $[M]_{C^{0,\gamma}(\overline{\Om_{s_{0}}})}$ and the $C^{2}$ regularity of $\partial \Om$, such that
\begin{equation}\label{eq:weighted trace inequality}
        \int_{\partial\Om} \left|F\right|^2\,dx \leq C \int_{\Om}\left[ \left|F\right|^2 +d_{\partial\Om}(x)\left|\nabla F\right|^2\right]\,dx,
    \end{equation}
 for every $F: \Omega \to \mathbb R^N$ such that 
 $F\in W^{1,2}\left(\Om\right)$, ${\rm div} F=0$, and  $\nabla F M$ is symmetric.
\\
    Moreover, there exists  a constant  $\tilde{C}$, depending on $N$, $s_{0}$, $\tilde{\lambda}$, $\tilde{\Lambda}$, $\gamma$, $[M]_{C^{0,\gamma}(\overline{\Om_{s_{0}}})}$, the diameter of $\Om$, and the $C^{2}$ regularity of $\partial \Om$, such that
\begin{equation}\label{eq:weighted trace Poincare}
        \int_{\partial\Om} \left|F \right|^2\,dx \leq \tilde{C}\int_{\Om}d_{\partial\Om}(x)\left|\nabla F \right|^{2}\,dx,
    \end{equation}
   for every $F$ as above such  
   that, in addition,
$\int_{\Om} F\,dx =0$.
    \end{theorem}

    \begin{proof}
       Since $\partial\Om\in C^2$, there exists $\tilde{s}>0$, depending on the $C^2$ regularity of $\partial\Om$, such that $d_{\partial\Om}\in C^{2}(\overline{\Om_{\tilde{s}}})$. 
       Set $s = \frac{1}{2}\min\{\tilde{s}\,,\,s_{0}\}$.\\
        Let $\varphi \in C^{\infty}_{c}(B_{1}(0))$ be a nonnegative function such that $\int_{B_{1}(0)}\varphi(x)\,dx =1$. Given $x\in \Om_{s}$, define
        \begin{equation*}
            t(x) = \frac{d_{\partial \Om}(x)}{4} \quad \text{and}\quad \widetilde{M}(x) = \int_{\RR^{N}}t(x)^{-N}\varphi\left(\frac{x-y}{t(x)}\right) M(y)\,dy.
        \end{equation*}
Note that 
\begin{align}
    \label{dec_200}
    \int_{\RR^N}t(x)^{-N} \varphi\left(\frac{x-y}{t(x)}\right)\,{\color{black} dy} =1, 
\end{align}
and hence
\begin{align}
    \label{201}
\int_{\RR^N}\nabla_{x}\left(t(x)^{-N} \varphi\left(\frac{x-y}{t(x)}\right)\right)\,{\color{black} dy}=0.
\end{align}
        Since $\varphi$ is supported in $B_{1}(0)$, the integral in the  definition of $\widetilde{M}(x)$ is just extended to $B_{t(x)}(x)$, which is contained in $\Om_{s}\subset \Om_{s_{0}}$. As a consequence, 
        \begin{equation}\label{eq:step 1.1 in weighted trace}
            \left|\widetilde{M}(x)-M(x)\right| = \left|\int_{\RR^N}t(x)^{-N}\varphi\left(\frac{x-y}{t(x)}\right)\left(M(y)-M(x)\right)\,dy\right|\leq \frac{1}{4}[M]_{C^{0,\gamma}(\Om_{s_{0}})}d_{\partial\Om}(x)^{\gamma},
        \end{equation}
        where we have used the fact that $M\in C^{0,\gamma}(\overline{\Om_{s_{0}}})$.
           In particular,  $\widetilde{M}(x) = M(x)$ for   $x\in \partial\Om$.
        \\
       Since $\left|\nabla d_{\partial\Om}(x)\right|\leq 1$ for  $x\in\Om_{s_{0}/2}$, one has that
        \begin{equation*}
            \left|\nabla_{x}\left(t(x)^{-N}\varphi\left(\frac{x-y}{t(x)}\right)\right)\right|\leq C_{1}t(x)^{-N-1}\varphi\left(\frac{x-y}{t(x)}\right) + C_{1}t(x)^{-N-1}\left|\nabla \varphi\left(\frac{x-y}{t(x)}\right)\right|, 
        \end{equation*}
        for  $x\in \Om_{s}$ and  $y\in B_{t(x)}(x)$, 
        and for some constant $C_{1}$   depending only on $N$.
       Therefore,
        \begin{equation}\label{eq:bound on derivative of N}
            \begin{split}
                \left|\nabla \widetilde{M}(x)\right|&= \left|\int_{\RR^N}\nabla_{x}\left(t(x)^{-N}\varphi\left(\frac{x-y}{t(x)}\right)\right)\left[M(y)-M(x)\right]\,{\color{black}dy}\right|\\
                &\leq C_{1}[M]_{C^{0,\gamma}(\overline{\Om_{s_{0}}})}\int_{\RR^N} \left(t(x)^{-N-1}\varphi\left(\frac{x-y}{t(x)}\right) + t(x)^{-N-1}\left|\nabla \varphi\left(\frac{x-y}{t(x)}\right)\right|\right) |x-y|^{\gamma}\,dy \\
                &\leq C_{1}[M]_{C^{0,\gamma}(\overline{\Om_{s_{0}}})}\left(1+\left\|\nabla \varphi\right\|_{L^{1}(\RR^N)}\right)d_{\partial\Om}(x)^{\gamma-1}.
            \end{split}
        \end{equation}
        For each $i=1,\cdots,N$ define the vector fields $R_{i}:\Omega \to \mathbb R^N$ and the functions $f_{i}: \Omega \to \mathbb R$ as
        \begin{equation*}       
            \left(R_{i}\right)_{j} = \sum_{k=1}^{N} \left(\widetilde{M}_{jk}\frac{\partial F_{i}}{\partial x_{k}}-\widetilde{M}_{ik}\frac{\partial F_{j}}{\partial x_{k}}\right), \,\, j=1, \dots N, \quad \text{and}\quad  f_{i} =\sum_{j,k=1}^{N} \frac{\partial \widetilde{M}_{ik}}{\partial x_{j}}\frac{\partial F_{j}}{\partial x_{k}}.
        \end{equation*}
        Since $\nabla F M$ is symmetric, it follows that 
        \begin{equation}\label{eq:bound on R}
            \left|(R_{i})_{j}\right| = \left|\sum_{k=1}^{N}\left(\left(\widetilde{M}_{jk}-M_{jk}\right)\frac{\partial F_{i}}{\partial x_{k}}-\left(\widetilde{M}_{ik}-M_{ik}\right)\frac{\partial F_{j}}{\partial x_{k}}\right)\right| \leq [M]_{C^{0,\gamma}(\Om_{s_{0}})}d_{\partial\Om}(x)^{\gamma} \left|\nabla F\right|.
        \end{equation}
        Thanks to \eqref{eq:bound on derivative of N}, we also have
         \begin{equation}\label{eq:bound on f}
            \left|f_{i}\right| \leq N^2 C_{1} \left\|\nabla \varphi\right\|_{L^{1}(\RR^N)}d_{\partial\Om}(x)^{\gamma-1}\left|\nabla F\right|.
        \end{equation}
        From now on, the quantities depending on 
        $\varphi$ will be absorbed in the constants, 
        as  $\varphi$  is a fixed parameter independent of the statement.
        \\
        The assumption that $\div F =0$ implies that 
        \begin{equation}\label{eq:divergence of additional vector fields}
            \div\left(\widetilde{M}\nabla F_{i}\right) = \div R_{i} + f_{i} \,\, \text{in}\,\, \Om_{s}, 
        \end{equation}
       in the weak sense. 
        This assertion follows from the fact that  
        \begin{equation*}
            \int_{\Om_{s}}\left(\widetilde{M}\nabla F_{i}\right)\cdot \nabla\psi\,dx = \int_{\Om_{s}}R_{i}\cdot \nabla \psi - f_{i} \psi\,dx
        \end{equation*}
        for every $\psi\in W^{1,2}_0(\Om_{s})$.
        \\
        Choose a smooth cutoff function $\chi:\RR\rightarrow \RR$ with $0\leq \chi \leq 1$ and that equals $1$ on $\left[0,\frac{s}{3}\right]$ and vanishes on $\left[\frac{2s}{3},s\right]$. For $0<\eps< \frac{s}{3}$, set 
        $$
        D_{\eps} = \left\{x\in\Om: \eps< d_{\partial \Om}(x)<\frac{s}{2}\right\}\quad \text{and}\quad  \rho_{\eps}(x) =(d_{\partial\Om}(x)-\eps)\chi(d_{\partial\Om}(x))\quad \text{for}\,\,x\in D_{\eps}.
        $$ 
        For simplicity, we will use the notation $\{d_{\partial\Om}=\eps\}$ to denote the set $\{x\in \Om:d_{\partial\Om}(x)=\eps\}$.
        \\
        Testing \eqref{eq:divergence of additional vector fields} with $\rho_{\eps}F_{i}$ and integrating the term $\frac{1}{2}\left(N\nabla \rho_{\eps}\right)\cdot \nabla \left(F_{i}\right)^2$ by parts, yields the identity
        \begin{equation}\label{eq:step 1.2 in weighted trace}
        \begin{split}
            -\frac{1}{2}\int_{\{d_{\partial\Om} = \eps\}}F_{i}^2 \left(\widetilde{M}\nabla d \right)\cdot \nu_{\eps} d \cH^{N-1} &=\int_{D_{\eps}}\rho_{\eps}\,\nabla F_i\cdot \left(\widetilde{M}\nabla F_i\right) dx
            -\frac{1}{2}\int_{D_{\eps}}\div(\widetilde{M}\nabla\rho_{\eps})F_{i}^2 \,dx\\
            &-\int_{D_{\eps}}R_i\cdot\nabla(\rho_{\eps} F_i) dx +\int_{D_{\eps}} f_i\rho_{\eps} F_i\, dx,
       \end{split}
        \end{equation}
        where $\nu_{\eps}$ denotes the outward unit normal to $\partial D_{\eps}$ on $\{d_{\partial\Om}=\eps\}$. 
        Notice  that $\rho_{\eps}F_{i}$ has zero trace on $\partial D_{\eps}$, and hence it is an admissible test function for the weak formulation of \eqref{eq:divergence of additional vector fields}. 
\\
        Since $M$ satisfies \eqref{eq:assumption on A}, we also have that 
        \begin{equation}\label{eq:step 1.3 in weighted trace}
            \tilde{\lambda}|\xi|^2\leq \widetilde{M}(x)\xi\cdot \xi\leq \tilde{\Lambda}|\xi|^{2}\quad \text{for}\,\, \xi\in \RR^N \text{and}\,\, x\in \overline{\Om}_{s}.
        \end{equation}
        Hence, 
        \begin{equation}\label{eq:step 2.1 in weighted trace}
            \rho_{\eps}(x)\,\nabla F_i(x)\cdot \left(\widetilde{M}(x)\nabla F_i(x)\right)\leq \tilde{\Lambda} d_{\partial\Om}(x) \left|\nabla F(x)\right|^2 \quad \text{for $x\in D_{\eps}$.} 
        \end{equation}
        By \cite[Lemma $14.17.$]{GT} we have that there exists a constant $C_{2}$ depending only on $s$ and the $C^2$ regularity of $\partial\Om$, such that $\left\|\nabla^2 d_{\Om}\right\|_{L^{\infty}(\Om_{s}}\leq C_{2}$. Owing to this bound, it follows from the 
        definition of $\widetilde{M}$ and \eqref{eq:bound on derivative of N} that 
        \begin{equation}\label{eq:step 2.2 in weighted trace}
            \left|\div(\widetilde{M}(x)\nabla \rho_{\eps}(x))\right|\leq C_{3}(1+d_{\partial\Om}(x)^{\gamma-1})\,\,\text{for }\,\, x\in \Om_{s},
        \end{equation}
        for some constant $C_{3}$ depending only on $N$, $s_{0}$, $\|M\|_{C^{0,\gamma}(\overline{\Om_{s_{0}}})}$ and on the $C^2$ regularity of $\partial\Om$. Here, we have also made use of the fact that $\|\chi\|_{C^{2}([0,s])}$ depends only on $s$, which in turn only depends on $s_{0}$ and on the $C^2$ regularity of $\partial\Om$. 
        \\ From
       \eqref{eq:bound on R}, we can also infer that
        \begin{equation}\label{eq:step 2.3 in weighted trace}
            \left|R_{i}(x)\cdot \nabla \left(\rho_{\eps}(x)F_{i}(x)\right)\right|\leq C_{4} \left(d_{\partial\Om}(x)^{\gamma+1}\left|\nabla F(x)\right|^2 +\left(d_{\partial\Om}(x)^{\gamma+1}+d_{\partial\Om}(x)^{\gamma}\right)\left|F(x)\right|\left|\nabla F(x)\right|\right) \quad \text{for$x\in \Om_{s}$,}
        \end{equation}
        for some constant $C_4$ depending only on $N$, $[M]_{C^{0,\gamma}(\overline{\Om_{s_{0}}})}$, $s_{0}$, and the $C^2$ regularity of $\partial\Om$.
\\ Moreover, by \eqref{eq:bound on f}, 
        \begin{equation}\label{eq:step 2.4 in weighted trace}
            \left|f_{i}(x)\rho_{\eps}(x)F_{i}(x)\right|\leq C_{5} d_{\partial\Om}(x)^{\gamma}\left|\nabla F(x)\right|\left|F(x)\right|,
        \end{equation}
        where $C_{5}$ is a positive constant depending only on $N$.\\
        Combining \eqref{eq:step 2.1 in weighted trace}-\eqref{eq:step 2.4 in weighted trace} and using \eqref{eq:step 1.2 in weighted trace} yield 
         \begin{equation}
            \begin{split}
                -\int_{\{d_{\partial\Om} = \eps\}}F_{i}^{2} \left(\widetilde{M}\nabla d \right)\cdot \nu_{\eps}\,d\cH^{N-1} &\leq C_{6}\int_{D_{\eps}}\left[d_{\partial \Om}\left|\nabla F\right|^2 + (1+d_{\partial\Om}^{\gamma-1})\left|F\right|^{2} + d_{\partial\Om}^{\gamma}\left|F\right|\left|\nabla F\right|\right]\,dx\\
                &\leq 2C_{6}\int_{D_{\eps}}\left[d_{\partial \Om}\left|\nabla F\right|^2 + \left(1+d_{\partial\Om}^{\gamma-1} + d_{\partial\Om}^{2\gamma-1}\right)\left|F\right|^{2}\right]\,dx,
            \end{split}
        \end{equation}
    where $C_{6}$ is a positive constant dependent only on $N$, $s_{0}$, $\|M\|_{C^{0,\gamma}(\overline{\Om_{s_{0}})}}$, $\tilde{\Lambda}$, and the $C^{2}$ regularity of $\partial\Om$. Notice that the second inequality holds thanks to the Cauchy-Schwarz inequality.\\
       Inasmuch as $\nabla d_{\partial \Om}(x) = -\nu_{\eps}(x)$ for  $x\in\{d_{\partial \Om}(x)=\eps\}$, it follows from \eqref{eq:step 1.3 in weighted trace} that
        \begin{equation*}
            \int_{\{d_{\partial\Om} = \eps\}}F_{i}^{2} \,d\cH^{N-1} \leq \frac{2C_{6}}{\tilde{\lambda}}\int_{D_{\eps}}\left[d_{\partial \Om}\left|\nabla F\right|^2 + \left(1+d_{\partial\Om}^{\gamma-1} + d_{\partial\Om}^{2\gamma-1}\right)\left|F\right|^{2}\right]\,dx.
        \end{equation*}
{\color{black} Given any $\theta \geq 0$, the following  weighted Sobolev type inequality 
\begin{equation}\label{eq:weighted inequality}
            \int_{\Om}d_{\partial\Om}(x)^{\theta-1}\left|v\right|^2\,dx\leq K_{2}\int_{\Om} \left[\left|v\right|^2+  d_{\partial\Om}(x)\left|\nabla  v\right|^2\right]\,dx
        \end{equation}
   holds for some constant $K_2$, depending on $\theta$ and $\Omega$, and   for every $v \in W^{1,2}(\Om)$.
This   is a consequence of \cite[Theorem 8.4]{Kufner}.}
\\ Applying the inequality \eqref{eq:weighted inequality} twice, with $\theta = \gamma-1$ and $\theta = 2\gamma-1$, one can deduce that
        \begin{equation}\label{eq:step 3 in weighted trace}
            \int_{\{d_{\partial\Om} = \eps\}}\left|F_{i}\right|^2\,d\cH^{N-1} \leq C_{7}\int_{\Om} \left|F\right|^2 + d_{\partial\Om}\left|\nabla F\right|^2\,dx.
        \end{equation}
        where $C_{7}$ is a positive constant dependent only on $N$, $s_{0}$, $\tilde{\lambda}$, $\tilde{\Lambda}$, $\gamma$, $\|M\|_{C^{0,\gamma}(\overline{\Om_{s_{0}})}}$, and the $C^{2}$ regularity of $\partial\Om$.
        \\
       Passing to the limit  in \eqref{eq:step 3 in weighted trace} as  $\eps\to 0$ and adding in $i$ yield the inequality \eqref{eq:weighted trace inequality}, with $C = NC_{7}$.
        \\
       Finally,  under the additional assumption that  $\int_{\Om}F\,dx =0$,  the inequality \eqref{eq:weighted trace Poincare} follows from \eqref{eq:weighted trace inequality} and  \cite[Lemma 3.1]{MP}.
    \end{proof}
  
\begin{proof}[Proof of Theorem~\ref{thm:Main stability result}]
  
  Since $\nabla u \in C^{0,\alpha}(\overline{\Om})$, by setting
    \begin{equation}\label{eq:s_0}
        s_{0} = \left(\frac{\min_{y\in \partial\Om}|\nabla u(y)|}{2[\nabla u]_{C^{0,\alpha}(\overline{\Om})}}\right)^{1/\alpha},
    \end{equation}
    we have that $$\min_{x\in \overline{\Om_{s_{0}}}}\left|\nabla u(x)\right|\geq \frac{1}{2}\min_{x\in \partial\Om}\left|\nabla u(x)\right| \quad   
\text{if $x\in \Om_{s_{0}}$.}$$ 
    The assumption  $H\in C_{\text{loc}}^{2,\gamma}\left(\RR^N\setminus\{0\}\right)$, entails that 
    $\nabla_{\xi}^{2}V(\nabla u)\in C^{0,\alpha \gamma}\left(\overline{\Om_{s_{0}}}\right)$. Moreover, the norm $\|\nabla_{\xi}^{2}V(\nabla u)\|_{C^{0,\alpha \gamma}}\left(\overline{\Om_{s_{0}}}\right)$ can be bounded by a constant depending only on $p$, $\|H\|_{C^{2,\gamma}(\mathbb{S}^{N-1})}$ and $\|\nabla u\|_{C^{0,\alpha}(\overline{\Om})}$.
\\
    Owing to equation \eqref{ellip-Vp} and the homogeneity of $V$, 
        \begin{equation}\label{sep3}
            \lambda_p H(\nabla u(x))^{p-2} I \leq \nabla^{2}_{\xi}V(\nabla u(x))\leq \Lambda_p H(\nabla u(x))^{p-2} I  \quad \text{for $x\in \Omega$},
        \end{equation}
    where the constants $\Lambda_p \geq \lambda_p>0$ are given by \eqref{lambdap}.\\
    Set 
    $$
    {x_0}= \frac{1}{|\Om|}\int_{\Om}x-\nabla_{\xi}V(\nabla u)\,dx,
    $$
    and define the function $\phi: \Omega \to \mathbb R$ as $\phi = \nabla_{\xi}V(\nabla u)-(x-{x_0})$. 
    Since $\phi \in W^{1,2}(\Om)$, $\div\phi = 0$ and the matrix $\nabla \phi \nabla_{\xi}^{2}V(\nabla u)$ is symmetric, we can apply Theorem~\ref{thm:weighted trace poincare} with $F=\phi$, $M = \nabla_{\xi}^{2}V(\nabla u)$ and $s_0$ as in \eqref{eq:s_0} to conclude that 
    \begin{equation}\label{eq:step 1 in main stability}
        \int_{\partial\Om} \left|\nabla_{\xi}V(\nabla u)-(x-{x_0})\right|^2\,dx \leq \tilde{C}\int_{\Om}d_{\partial\Om}(x)\left|W-I \right|^{2}\,dx,
    \end{equation}
    where the constant $\tilde{C}$ depends on $N$, $p$, the constants $\lambda$ and $\Lambda$ appearing in \eqref{eq:ellipticity assumption on V}, $\gamma$, $\|H\|_{C^{2,\gamma}(\mathbb{S}^{N-1})}$, the diameter of $\Om$, and the $C^{2}$ regularity of $\partial\Om$.
\\
    Equation \eqref{eq:norm equivalency} ensures that
    \begin{equation}\label{eq:step 1.1 in main stability}
        d_{\partial\Omega}(x)\leq \sqrt{\frac{\Lambda}{2}}d_{\partial \Omega}^{H_{0}}(x) \quad \text{for} \,\,x \in \RR^N.
    \end{equation}
    An application of Lemma \ref{lem:quantitative version of lemma 3.2 in CS}, with $B = \nabla^{2}_{\xi}V(\nabla u(x))$ and $D=\nabla^2 u$ tells us that
\begin{equation}\label{eq:quantitative Newton ine for W}
        \tr\left(W^2\right)-\frac{(\tr\, W)^2}{N}\leq\left|W-I_{N}\right|^2\leq N^{2}\frac{\Lambda_p}{\lambda_p}\left(\tr\left(W^2\right)-\frac{(\tr\,W)^2}{N}\right).
\end{equation}
    Combining equations 
    \eqref{eq:step 1 in main stability} -- \eqref{eq:quantitative Newton ine for W} with 
    Lemma~\ref{lem:growth estimate for u} yields:
    \begin{equation}\label{eq:step 2 in main stability}
        \int_{\partial\Om} \left|\nabla_{\xi}V(\nabla u)-(x-{x_0})\right|^2\,dx \leq N^{2}\frac{\sqrt{\Lambda}\Lambda_p}{\sqrt{2} \lambda_{p}K_{1}}\tilde{C}\int_{\Om}(-u(x))\left[\tr(W(x)^{2})-\frac{\tr(W(x))^{2}}{N}\right]\,dx.
    \end{equation}
It remains to prove \eqref{eq:L2 to L2 stability}.
Since the right-hand side of that equation attains its minimum for
\begin{equation}\label{eq:choice of mu}
    \mu = \frac{1}{\mathcal{H}^{N-1}(\partial\Om)}\int_{\partial\Om} H(\nabla u)\,d\mathcal{H}^{N-1},
    \end{equation}
it suffices to establish the inequality in question for this value of $\mu.$\\
From Theorem \ref{thm:Integral Identity Anisotropic Problem} and Hölder's inequality, we obtain that 
    \begin{equation*}
        \begin{split}
            \int_{\Om}(-u(y))\left[\tr(W(y)^2)-\frac{(\tr\,W(y))^2}{N}\right]\,dy&= (p-1)\int_{\partial\Om}\left(V(\nabla u)-\frac{\mu^p}{p}\right) \phi(x)\cdot\nu(x) \,d\mathcal{H}^{N-1}(x)\\
            &\leq (p-1)\left\|\phi\right\|_{L^{2}(\partial\Om)}\left\|V(\nabla u)-\frac{\mu^p}{p}\right\|_{L^{2}(\partial\Om)}.
        \end{split}
    \end{equation*}
As $\displaystyle\min_{y\in \partial \Om}H(\nabla u(y))\leq\mu\leq \,\displaystyle\max_{y\in \partial \Om}H(\nabla u(y))$, it follows from the fundamental theorem of calculus that
    \begin{equation*}
        \int_{\Om}(-u(y))\left[\tr(W(y)^2)-\frac{(\tr\,W(y))^2}{N}\right]\,dy \leq (p-1)\left\|H(\nabla u)\right\|_{L^{\infty}(\Om)}^{p-1}\left\|\phi\right\|_{L^{2}(\partial\Om)}\left\|H(\nabla u)-\mu\right\|_{L^{2}(\partial\Om)}.
    \end{equation*}
Coupling the latter inequality with \eqref{eq:step 2 in main stability}, we obtain \eqref{eq:L2 to L2 stability} with $C= N^{2}(p-1)\left\|H(\nabla u)\right\|_{L^{\infty}(\Om)}^{p-1}\frac{\sqrt{\Lambda}\Lambda_{p}}{\sqrt{2}\lambda_{p}K_{1}}\tilde{C}$.
  
\end{proof}
     We are now in a position to accomplish the proof of Theorem \ref{thm:closeness to one ball}.
\begin{proof}[Proof of Theorem \ref{thm:closeness to one ball}] 
Assume that $u$ is the weak solution to the problem \eqref{eq:general torsion problem}. 
To begin with, fix any $z\in \RR^N$ and   note that
\begin{equation}\label{eq:easy inequality}
\| R \, \nu_H - (x-z) \|_{L^2(\partial\Omega)} \geq \frac{\sqrt{\lambda}}{\sqrt{2}}  \| R - H_{0}(x-z) \|_{L^2(\partial \Omega)}.
\end{equation}
This inequality is a consequence of the following chain:
\begin{equation*}
    \begin{split}
          |R \, \nu_H - (x-z)| & \ge \frac{\sqrt{\lambda}}{\sqrt{2}}
        \max\big\{
        H_0 \left( R \, \nu_H - \left( x-z \right)  \right), H_0 \left( \left( x-z \right) \, - \, R  \right)\big\}
        \geq \frac{\sqrt{\lambda}}{\sqrt{2}}\left| H_0 \left( R \,  \nu_H \right) - H_0 \left( x-z \right) \right|\\
        &= \frac{\sqrt{\lambda}}{\sqrt{2}}\left| R \, H_0( \nu_H)  - H_0 \left( x-z \right) \right| = \frac{\sqrt{\lambda}}{\sqrt{2}}\left| R - H_0 \left( x-z \right) \right|,
    \end{split}
\end{equation*}
which  holds by \eqref{eq:norm equivalency}, the reverse triangle inequality \eqref{rev-triang} applied to   $H_0$, and the equality
\begin{equation}\label{eq:H_0(nu_H)=1}
H_0( \nu_H ) =1,
\end{equation}
a consequence of
\eqref{eq: def_anisotropic normal} and \eqref{eq:property 2 grad of norms}.
\\ 
Hence, the inequality \eqref{eq: W12 stability result} will follow if we show that
\begin{equation}\label{eq: step 1 in W12 stability}
    \nr R \, \nu_H - (x-z) \nr_{L^2(\partial\Omega)} \le C \nr H(\nabla u) - R^{1/(p-1)} \nr_{L^2(\partial\Omega)},
\end{equation}
    where $R$ is as in the statement and $C$ is a  positive constant depending on $N$, $p$, $\lambda$, $\Lambda$, $\gamma$, $\|H\|_{C^{2,\gamma}(\mathbb{S}^{N-1})}$, the diameter of $\Omega$, and the $C^{2}$ regularity of~$\partial \Omega$.
\\ By the triangle inequality, 
\begin{equation}\label{eq:step 2 in W12 stability}
    \left\|R\nu_{H}-(x-z)\right\|_{L^{2}(\partial \Omega)}\leq  \left\|H^{p-1}(\nabla u)\nu_{H}-(x-z)\right\|_{L^{2}(\partial \Omega)}+\left\|R\nu_{H}-H^{p-1}(\nabla u)\nu_{H}\right\|_{L^{2}(\partial \Omega)}.
\end{equation}
The two norms on the right-hand side of the latter inequality will be estimated separately.
Consider the first one. Since $\frac{\nabla u}{|\nabla u|} = \nu$  on $\partial\Om$, equation \eqref{eq:derivative of norm} implies that
\begin{equation*}
    \begin{split}
    \left\|H^{p-1}(\nabla u)\nu_{H}-(x-z)\right\|_{L^{2}(\partial \Omega)}= \left\|H^{p-1}(\nabla u)\nabla_{\xi}H(\nabla u)-(x-z)\right\|_{L^{2}(\partial \Omega)}=\left\|\nabla_{\xi}V(\nabla u) -(x-z)\right\|_{L^{2}(\partial \Omega)}.
    \end{split}
\end{equation*}
An application of \eqref{eq:L2 to L2 stability} with $\mu = R^{1/(p-1)}$ tells us that   there exists $x_0\in \RR^N$ such that
\begin{equation}\label{eq:step 3 in W12 stability}
    \left\|H^{p-1}(\nabla u)\nu_{H}-(x-{x_0})\right\|_{L^{2}(\partial \Omega)}\leq  {C}
    \nr H(\nabla u) - R^{1/(p-1)} \nr_{L^2(\partial\Omega)}.
\end{equation}
As for the second norm on the right-hand side of  \eqref{eq:step 2 in W12 stability}, note that, by \eqref{eq:norm equivalency}, \eqref{eq:H_0(nu_H)=1}, and the fundamental theorem of calculus, 
\begin{equation}\label{eq:step 4 in W12 stability}
    \begin{split}
        \left\|R\nu_{H}-H^{p-1}(\nabla u)\nu_{H}\right\|_{L^{2}(\partial \Omega)}&\leq \frac{\sqrt{\Lambda}}{\sqrt{2}}\left\|\left(R-H^{p-1}(\nabla u)\right)H_{0}(\nu_{H})\right\|_{L^{2}(\partial \Omega)} =   \frac{\sqrt{\Lambda}}{\sqrt{2}} \left\|R-H^{p-1}(\nabla u)\right\|_{L^{2}(\partial \Omega)}\\
        &\leq C_{8}\left\|R^{1/(p-1)}-H(\nabla u)\right\|_{L^{2}(\partial \Omega)},
    \end{split}
\end{equation}
where
\begin{equation}\label{eq:step 5 in W12 stability}
    C_{8} = \frac{\sqrt{\Lambda}}{\sqrt{2}} (p-1)\displaystyle\max_{x\in\partial\Omega} \left\{H^{p-2}(\nabla u(x))\,,\, R^{\frac{p-2}{p-1}} \right\}.
\end{equation}
Observe that
\begin{equation}\label{eq:lower and upper bound on R}
    \min_{y\in\partial\Omega} H^{p-1}(\nabla u(y))\leq R \leq \max_{y\in\partial\Omega} H^{p-1}(\nabla u(y)).
\end{equation}
Therefore, by Lemma \ref{lem:Hopf type lemma for anisotropic torsion} and by \eqref{eq: C 1 alpha regularity},  $R$ admits lower and upper estimates by positive constants depending only on $N$, $p$,  $\lambda$, $\Lambda$, the diameter of $\Om$, and the $C^2$ regularity of $\partial \Om$.\newline
Consequently, the constant $C_{8}$ defined in \eqref{eq:step 5 in W12 stability} is bounded by a constant depending on the same quantities.
Making use of \eqref{eq:step 3 in W12 stability} and \eqref{eq:step 4 in W12 stability} to bound the right-hand side of \eqref{eq:step 2 in W12 stability} yields: 
\begin{equation*}
\begin{split}
    &\left\|R\nu_{H}-(x-{x_0})\right\|_{L^{2}(\partial \Omega)}\leq \left({C}+C_{8}\right)\left\|R^{1/(p-1)}-H(\nabla u)\right\|_{L^{2}(\partial \Omega)}. 
\end{split}
\end{equation*}
 From the latter inequality and \eqref{eq:easy inequality}, we obtain 
 \begin{equation}
 \label{eq: W12 stability result'}
        \begin{split}
        &\nr R - H_{0}(x-{x_0}) \nr_{L^2(\partial \Omega)} + \left\|R\nu_{H}-(x-{x_0})\right\|_{L^{2}(\partial \Omega)}\leq \overline C \,\|R^{1/(p-1)}-H(\nabla u)\|_{L^{2}(\partial \Omega)}
        \end{split}
        \end{equation}
 with   $\overline C=c\left(1+\frac{\sqrt{2}}{\sqrt{\lambda}}\right)\left({C}+C_{8}\right)$, for some absolute constant  $c$.{\color{black}
    \smallskip
    \par\noindent
     It remains to show that the Lipschitz decay in \eqref{eq: W12 stability result} is optimal for every $p>1$ and every $H$ as in the statement. To this purpose, we exhibit a family of domains $\Omega^{\ve}$, whose diameter and $C^2$ regularity of the boundary are  uniformly bounded in $\ve$, for which the right-hand side of \eqref{eq: W12 stability result} is at most of order $\ve$, whereas the left-hand side is at least of order $\ve$, whatever $x_0$ is. The domains $\Omega^{\ve}$ are obtained by perturbing the support function $H$ of the Wulff shape $B_1^{H_0}(0)$.
    \\ The domain  $\Omega^{\ve}$ is defined as follows. Let $G:\RR^N\to [0,\infty)$ be the function defined as $$G(\xi)= \frac{\xi_1^2}{|\xi|} \quad \text{if $\xi\neq 0$,} $$ and $G(0)=0$. It is positively homogeneous of degree one and smooth in $\RR^N\setminus\{0\}$. Denote by  $X$ the finite-dimensional linear space of functions on $\mathbb S^{N-1}$ of the form
    $aH(\eta)+b\cdot\eta$, for $\eta \in \mathbb S^{N-1}$, for some some $a\in\RR$ and $b\in\RR^N$.
 We claim that $G\notin X$. Indeed, assume that $G(\eta)=aH(\eta)+b\cdot\eta$ on $\mathbb S^{N-1}$ for some $a\in\RR$ and $b\in\RR^N$, and let $e_1,\dots,e_N$ be the canonical basis of $\RR^N$. Adding the equalities at $\eta=e_2$ and $\eta=-e_2$ yields $0=a\big(H(e_2)+H(-e_2)\big)$, whence $a=0$. Adding those at $\eta=e_1$ and $\eta=-e_1$ then yields $2=0$, a contradiction. Therefore,
    \begin{equation}\label{eq:sharp distance}
        \delta = \min_{J\in X}\|G-J\|_{L^2(\mathbb S^{N-1})}>0.
    \end{equation}
    By the second identity in \eqref{eq:inner product grad of norm with point}, one has that $\nabla^2_\xi H(\eta)\eta=\nabla^2_\xi G(\eta)\eta=0$ for $\eta\in\mathbb S^{N-1}$. Moreover, $\nabla_\xi^2H(\eta)$ is positive definite on $\eta^\perp$, uniformly in $\eta$. To see this, given $\xi\in\eta^\perp$, write $\xi=\zeta+t\eta$ with $t\in\RR$ and $\zeta\cdot\nabla_\xi H(\eta)=0$, which is possible since $\nabla_\xi H(\eta)\cdot\eta=H(\eta)>0$. Then $|\zeta|^2=|\xi|^2+t^2$, and, by \eqref{eq:ellipticity assumption on V},
    \begin{equation*}
        \nabla_\xi^2H(\eta)\xi\cdot\xi=\nabla_\xi^2H(\eta)\zeta\cdot\zeta=\frac{\nabla_\xi^2H^2(\eta)\zeta\cdot\zeta}{2H(\eta)}\geq\frac{\lambda}{2H(\eta)}|\xi|^2.
    \end{equation*}
    Consequently, there exists $L>0$, depending on $\lambda$, $\Lambda$ and $N$,  such that the functions $LH+G$ and $LH-G$ are convex in $\RR^N$.
    \\ For $0<\ve\leq\frac1{2L}$, set $$H_ \ve=H+\ve G.$$ Since $H_ \ve=(1-L\ve)H+\ve(LH+G)$, the function $H_ \ve$ is convex, positively homogeneous of degree one, and positive in $\RR^N\setminus\{0\}$. Hence, it is the support function of a convex body, whose interior we denote by $\Omega^{\ve}$. Furthermore, $\nabla _\xi^2H_ \ve\geq\frac12\nabla^2_\xi H$, so that the eigenvalues of the restriction of $\nabla _\xi^2H_ \ve(\eta)$ to $\eta^\perp$ are bounded from above and from below by positive constants independent of $\ve$ and $\eta$. Therefore, $\partial\Omega^{\ve}\in C^2$, and since $\nabla _\xi H_ \ve =\nabla_\xi H +\ve\nabla _\xi G$,
    the map
    \begin{equation*}
            \nabla _\xi H_ \ve :\mathbb S^{N-1}\to\partial\Omega^{\ve}
    \end{equation*}
    is a $C^1$ diffeomorphism. Moreover, 
    \begin{align}
        \label{dec_202}
        \text{ $\eta$ is the outward unit normal to $\partial\Omega^{\ve}$ at $\nabla _\xi H_ \ve(\eta)$,}
    \end{align}
    see \cite[Corollary 1.7.3]{Schneider}. The Jacobian of $\nabla _\xi H_ \ve(\eta)$ is the determinant of the above restriction. Thus, there exist constants $c_2\geq c_1>0$, independent of $\ve$, such that
    \begin{equation}\label{eq:sharp jacobian}
        c_1\int_{\mathbb S^{N-1}}\psi(\nabla _\xi H_ \ve (\eta))\,d\mathcal H^{N-1}(\eta)\leq\int_{\partial\Omega^{\ve}}\psi(x)\,d\mathcal H^{N-1}(x)\leq c_2\int_{\mathbb S^{N-1}}\psi(\nabla _\xi H_ \ve(\eta))\,d\mathcal H^{N-1}(\eta)
    \end{equation}
    for every continuous function $\psi:\partial\Omega^{\ve}\to[0,\infty)$. In particular, the diameter, the surface area and the $C^2$ regularity of $\partial\Omega^{\ve}$ are controlled uniformly in $\ve$, and the constant $C$ in \eqref{eq: W12 stability result} can be chosen independent of $\ve$ for the domains $\Omega^{\ve}$.
    \\ We first establish an upper bound for the deviation of the Neumann datum. Let $u_\ve$ be the solution to \eqref{eq:general torsion problem} in $\Omega^{\ve}$, and let $R_\ve$ be the corresponding radius defined as in \eqref{R}, with $\Omega$ and $u$ replaced by $\Omega^{\ve}$ and $u_\ve$ . Fix $\eta\in\mathbb S^{N-1}$ and set
    \begin{equation*}
        x=\nabla _\xi H_ \ve(\eta),\qquad r_\ve^{\pm}=1\pm L\ve,\qquad y^{\pm}=x-r_\ve^{\pm}\nabla_\xi H(\eta).
    \end{equation*}
    The functions $H_ \ve-r_\ve^-H=\ve(LH+G)$ and $r_\ve^+H-H_ \ve=\ve(LH-G)$ are convex and positively homogeneous of degree one. 
    Therefore, $\Phi(\xi)\geq\Phi(\eta)+\nabla_\xi\Phi(\eta)\cdot(\xi-\eta)=\nabla_\xi\Phi(\eta)\cdot\xi$ for $\xi\in\RR^N$, where $\Phi$ denotes either of these two functions. Hence,
    \begin{equation*}
        y^-\cdot\xi+r_\ve^-H(\xi)\leq H_ \ve(\xi)\leq y^+\cdot\xi+r_\ve^+H(\xi)\quad\text{for $\xi\in\RR^N$.}
    \end{equation*}
    Since $H$ is the support function of $B_1^{H_0}(0)$, this means that
    \begin{equation}\label{eq:sharp inclusions}
        B^{H_0}_{r_\ve^-}(y^-)\subset\Omega^{\ve}\subset B^{H_0}_{r_\ve^+}(y^+),
    \end{equation}
    and, by \eqref{eq:property 2 grad of norms}, the point $x$ belongs to the boundary of all the three sets. Thus, $\eta$ is their common outward unit normal at $x$. Now, let $v^{\pm}$ be the functions given by \eqref{eq:model solution}, with $x_0=y^{\pm}$ and $r=r_\ve^{\pm}$. By Theorem \ref{cor:Anisotropic Overdetermined Problem} and its proof, they solve \eqref{eq:general torsion problem} in the respective Wulff balls, and $H(\nabla v^{\pm})=(r_\ve^{\pm})^{1/(p-1)}$ on their boundaries. Since $v^+\leq0=u_\ve$ on $\partial\Omega^{\ve}$, and $u_\ve\leq0=v^-$ on $\partial B^{H_0}_{r_\ve^-}(y^-)$ by Proposition \ref{lem: lemma 4.1 in CS}, we infer from Proposition \ref{lem:comparison for finsler p laplacian} that
    \begin{equation}\label{dec_203}
        v^+\leq u_\ve\,\,\,\text{in $\Omega^{\ve}$}\qquad\text{and}\qquad u_\ve\leq v^-\,\,\,\text{in $B^{H_0}_{r_\ve^-}(y^-)$.}
    \end{equation}
    The functions $v^+$, $u_\ve$, $v^-$  vanish at $x$, and their gradients at $x$ are nonnegative multiples of $\eta$. Evaluating the inequalities in \eqref{dec_203} at $x-t\eta$, dividing by $-t$ and letting $t\to0^+$, we obtain $|\nabla v^-(x)|\leq|\nabla u_\ve(x)|\leq|\nabla v^+(x)|$, whence, by the homogeneity of $H$ and the arbitrariness of $\eta$,
    \begin{equation}\label{eq:sharp gradient bounds}
        (1-L\ve)^{1/(p-1)}\leq H(\nabla u_\ve)\leq(1+L\ve)^{1/(p-1)}\quad\text{on $\partial\Omega^{\ve}$.}
    \end{equation}
    By an analogue of \eqref{eq:lower and upper bound on R} with $u$ replaced by $u_\ve$, the same bounds hold with $H(\nabla u_\ve)$ replaced by $R_\ve^{1/(p-1)}$. Since the surface area of $\partial\Omega^{\ve}$ is uniformly bounded, it hence follows that there exists a constant $c_3$, independent of $\ve$, such that
    \begin{equation}\label{eq:sharp upper}
        \|R_\ve^{1/(p-1)}-H(\nabla u_\ve)\|_{L^2(\partial\Omega^{\ve})}\leq c_3\,\ve.
    \end{equation}
    We next derive a 
   lower bound for the distance of $\Omega^\ve$ from Wulff balls. Let $x_0$ be any point in $\RR^N$. At $x=\nabla H_ \ve(\eta)$ we have that $x\cdot\eta=H_ \ve(\eta)$, and, 
 thanks to \eqref{dec_202}, $\eta_H\cdot\eta=H(\eta)$, where $\eta_H$ is the anisotropic normal to $\partial\Omega^\ve$ defined as in \eqref{eq: def_anisotropic normal}. Thus,
    \begin{equation*}
        \big(R_\ve\eta_H-(x-x_0)\big)\cdot\eta=(R_\ve-1)H(\eta)+x_0\cdot\eta-\ve G(\eta).
    \end{equation*}
    The first two terms on the right-hand side of this identity define a function in the space $X$. Hence, by \eqref{eq:sharp jacobian} and \eqref{eq:sharp distance},
\begin{equation}\label{eq:sharp lower}
        \left\|R_\ve\eta_H-(x-x_0)\right\|_{L^2(\partial\Omega^{\ve})}\geq\sqrt{c_1}\,\left\|(R_\ve-1)H(\eta)+x_0\cdot\eta-\ve G(\eta)\right\|_{L^2(\mathbb S^{N-1})}\geq\sqrt{c_1}\,\delta\,\ve
    \end{equation}
    for every $x_0 \in \mathbb R^N$.
    \\
  Now, assume, by contradiction, that the inequality \eqref{eq: W12 stability result} holds with its right-hand side replaced by 
$C\omega ( \|R^{1/(p-1)}-H(\nabla u)\|_{L^2(\partial\Omega)})$, where 
 $\omega:[0,\infty)\to[0,\infty)$
  is a function 
  such that $\omega(0)=0$ and $\omega(t)/t\to0$ as $t\to0^+$.  Applying the resulting inequality to $\Omega^{\ve}$, we deduce from \eqref{eq:sharp upper} and \eqref{eq:sharp lower} that $$\sqrt{c_1}\,\delta\,\ve\leq C\,\omega( \|R^{1/(p-1)}-H(\nabla u)\|_{L^2(\partial\Omega)})=o(\ve) \quad \text{as $\ve\to0^+$,}$$ a contradiction. 
}
    The proof is complete.
    \end{proof}
}
    
\begin{proposition}
\label{prop:sep}
Under the same assumptions as in Theorem \ref{thm:closeness to one ball}, the inequality \eqref{eq: W12 stability result} holds with $R$ defined as in \eqref{Rbis}.
\end{proposition}
\begin{proof} Let $u$ be the weak solution to the Dirichlet problem \ref{eq:general torsion problem}. By the divergence theorem and equation \eqref{eq:inner product grad of norm with point},   one has that 
\begin{equation}\begin{split}\label{sep11}
    N|\Om|&
    = \int_{\Om} \div\left(\nabla_{\xi}V(\nabla u)\right)\,dx = \int_{\partial\Om} \nabla_{\xi} V(\nabla u)\cdot \nu\,d\mathcal{H}^{N-1}\\
    &= \int_{\partial\Om}H^{p-1}(\nabla u)\nabla_{\xi}H(\nabla u)\cdot \nu\,d\mathcal{H}^{N-1} \\
    &= \int_{\partial\Om} H^{p-1}(\nabla u) H(\nu)\,d\mathcal{H}^{N-1}.
\end{split}
\end{equation}
Hence, via \eqref
{eq: def_anisotropic perimeter}, we deduce that equation \eqref{eq:lower and upper bound on R} also holds if $R$ is given by $R = \frac{N|\Om|}{P_{H}(\Om)}$.
This is the only property of $R$ which plays a role in the proof of \eqref{eq: W12 stability result'}. 
\end{proof}

\bigskip

\bigskip

\noindent
{\bf Note added in proof.}
{\it
After completing the present work, we became aware of the very recent preprint \lq\lq Y.Zhang and W.Zou, Stability of Serrin-Type overdetermined problems for the $p$-Laplacian and related operators, arXiv:2610.27953 (2026)",
containing a stability result for $p$-Laplace-type operators using a completely different approach based on continuous Steiner symmetrization. Their approach  requires convexity assumptions on the solution and the domain. Their result is limited to the isotropic setting and provides  a  H\"older-type rate of stability, measuring the $L^1$-distance of the domain from a ball in terms of the $L^\infty$-distance of the Neumann datum from a constant. The  result of the present paper is sharper under  several respects.  The $L^2$-distance which 
measures  closeness to a ball is stronger that the $L^1$-distance, and the $L^2$-distance measuring the deviation of the Neumann datum from a constant is weaker than the $L^\infty$-distance. 
{\color{black}
Moreover, the Lipschitz rate of stability established in Theorem \ref{thm:closeness to one ball} is  stronger then any H\"older rate. In fact, as shown in our work, it is the optimal one. 
}
Finally, no convexity assumptions is required in our result, which  also covers the anisotropic setting.
}

\bigskip

\bigskip

 \par\noindent {\bf Data availability statement.} Data sharing not applicable to this article as no datasets were generated or analyzed during the current study.

\bigskip
\par\noindent {\bf AI Statement.} {\color{black} Artificial intelligence tools (ChatGPT-Astra 6.3) were used  to optimize the result of Theorem~\ref{thm:weighted trace poincare}, to prove the optimality of the Lipschitz rate of stability of the inequality \eqref{eq: W12 stability result}, and for the final proofreading to detect typographical errors and misprints.}

\bigskip

\smallskip
\par\noindent
{\bf Funding}. This research was partly funded by:
\\ (i) GNAMPA   of the Italian INdAM - National Institute of High Mathematics (grant number not available)  (A.Cianchi, P.Salani);
\\ (ii) School of Mathematical Sciences Scholarship at Adelaide University (J.Gonçalves da Silva).
\\  (iii) 
Discovery Early Career Researcher Award (DECRA) DE230100954 “Partial Differential Equations: geometric aspects and applications”, Australian Research Council (ARC) (G.Poggesi)



    \bibliographystyle{abbrv}
       
\end{document}